\documentclass[12pt,a4paper,leqno]{article}
\usepackage{amsmath,amssymb,amsthm}
\usepackage{mathtools}
\usepackage[margin=28mm]{geometry}
\usepackage{xcolor}
\usepackage{tikz}
\usepackage[hyperfootnotes=false]{hyperref}

\numberwithin{equation}{section}
\newtheorem{theorem}{Theorem}[section]
\newtheorem{proposition}[theorem]{Proposition}
\newtheorem{lemma}[theorem]{Lemma}
\newtheorem{claim}[theorem]{Claim}
\newtheorem{externaltheorem}{Theorem}

\theoremstyle{remark}
\newtheorem{remark}[theorem]{Remark}
\DeclareMathOperator{\Var}{Var}

\newcommand{\ind}{\mathbf 1}
\newcommand{\PP}{\mathbb P}
\newcommand{\EE}{\mathbb E}
\newcommand{\ZZ}{\mathbb Z}
\newcommand{\conn}{\leftrightarrow}
\newcommand{\eps}{\varepsilon}
\newcommand{\av}{\overline\pi}
\newcommand{\nconn}{\nleftrightarrow}
\allowdisplaybreaks
\definecolor{ink}{gray}{0.10}
\definecolor{warm}{gray}{0.00}
\definecolor{sea}{gray}{0.35}
\hypersetup{hidelinks}

\title{Quasi-multiplicativity and scaling relations in three-dimensional critical percolation}
\author{Huankun Guo, Xinyi Li and Yinfei Zeng}
\date{}
\hypersetup{pdftitle={Quasi-multiplicativity and scaling relations in three-dimensional critical percolation},
 pdfauthor={Huankun Guo, Xinyi Li and Yinfei Zeng}}
\begin{document}
\begin{center}
{\Large\bfseries Quasi-multiplicativity and scaling relations\\[4pt]
in three-dimensional critical percolation\par}
\medskip
{\large Huankun Guo, Xinyi Li and Yinfei Zeng\par}
\end{center}
\begingroup
\renewcommand{\thefootnote}{}
\makeatletter
\renewcommand{\@makefntext}[1]{\noindent#1}
\makeatother
\footnotetext{\raggedright\textit{Huankun Guo}, School of Mathematical Sciences, Peking University.
\href{mailto:mikaguo@stu.pku.edu.cn}{\texttt{mikaguo@stu.pku.edu.cn}}\par
\textit{Xinyi Li}, Beijing International Center for Mathematical Research, Peking University.
\href{mailto:xinyili@bicmr.pku.edu.cn}{\texttt{xinyili@bicmr.pku.edu.cn}}\par
\textit{Yinfei Zeng}, School of Mathematical Sciences, Peking University.
\href{mailto:zyf123456@stu.pku.edu.cn}{\texttt{zyf123456@stu.pku.edu.cn}}}
\endgroup

\begin{abstract}
For critical nearest-neighbor bond percolation on \(\ZZ^3\), let
\(\pi(n)\) be the probability that the cluster of the origin reaches
distance \(n\). We prove that 1) the probability of crossing the annulus
from \(r\) to \(R\) is comparable to \(\pi(R)/\pi(r)\), uniformly in
\(1\le r\le R\); 2) the two-point function at distance \(n\) is of order
\(\pi(n)^2\), even for connections confined to a box of radius \(K_0n\)
for some fixed \(K_0\); 3) the probability that the cluster has at least
\(n^3\pi(n)\) vertices is of order \(\pi(n)\). Given an arm to
distance \(n\), we estimate the cluster volume in the box of radius \(n\)
on the scale \(n^3\pi(n)\). We obtain a superexponential upper tail
bound and a stretched-exponential lower tail bound. Using our results, it is possible to construct the incipient infinite cluster (IIC) and a comparison of percolation capacity with the capacity for
the kernel \(\pi(|x-y|)\). 
The proof uses
an annulus estimate from our companion paper~\cite[in preparation]{strict}.
\end{abstract}

\section{Introduction}\label{sec:intro}

Consider nearest-neighbor Bernoulli bond percolation on \(\ZZ^3\)
at its critical probability \(p_c\)~\cite{grimmett}. Write
\(\PP=\PP_{p_c}\) and let \(\mathcal C_0\) be the open cluster of
the origin. For \(x\in\ZZ^3\) put \(|x|=\|x\|_\infty\), and write
\(B(n)=\{x:|x|\le n\}\) and \(\partial B(n)=\{x:|x|=n\}\).
We take integer radii unless otherwise specified, rounding down
when necessary.
For \(0\le r\le R\) set
\[
 A_n=\{0\conn\partial B(n)\},\qquad \pi(n)=\PP(A_n),\qquad
 W(r,R)=\PP(B(r)\conn\partial B(R)).
\]
Splitting a simple open path at its first visit to \(\partial B(r)\)
and applying the BK inequality~\cite{bk} gives
\[
                     \pi(R)\le\pi(r)W(r,R).
\]
The reverse bound, up to a constant, says that
\(\PP(A_R\mid A_r)\) is comparable to the probability of a
crossing of the annulus.
The difficulty is that the arm and the crossing may meet
\(\partial B(r)\) at widely separated points.

We prove this bound and, in the course of the proof, obtain
a pointwise estimate on the two-point function. Write
\[
 \tau(x)=\PP(0\conn x),\quad \tau_s(x)=\PP(0\conn x\text{ in }B(s)),
 \quad \chi(n)=\sum_{x\in B(n)}\tau(x)=\EE|\mathcal C_0\cap B(n)|.
\]
We write \(f\asymp g\) if \(cg\le f\le Cg\), where the positive
constants \(c,C\) may change from line to line.

\begin{theorem}\label{thm:qm}
There are constants \(0<\kappa\le a<1\) such that for all \(1\le r\le R\),
\begin{equation}\label{eq:qm}
 c\left(\frac rR\right)^a
 \le \frac{\pi(R)}{\pi(r)}
 \asymp W(r,R)\le C\left(\frac rR\right)^\kappa .
\end{equation}
In particular,
\begin{equation}\label{eq:qm-three}
 W(r,R)\asymp W(r,s)W(s,R)\qquad(0\le r\le s\le R).
\end{equation}
Moreover, for some \(K_0<\infty\), uniformly in \(n\ge1\)
and \(n\le |x|\le 2n\),
\begin{equation}\label{eq:sharp-pair}
 \tau_{K_0n}(x)\asymp\tau(x)\asymp\pi(n)^2,\qquad
 \chi(n)\asymp n^3\pi(n)^2 .
\end{equation}
\end{theorem}

By \eqref{eq:sharp-pair},
given \(A_n\), each vertex at distance between \(n\) and \(2n\)
belongs to \(\mathcal C_0\) with probability of order \(\pi(n)\).
Summing over the annulus gives
\[
 \EE\big[|\mathcal C_0\cap(B(2n)\setminus B(n))|\mid A_n\big]
 \asymp n^3\pi(n)=:M(n).
\]
The same scale describes the typical volume inside \(B(n)\),
even if we count only vertices reached without leaving the box.
To make this precise, write
\[
 U_n=\#\{x\in B(n):0\conn x\text{ in }B(n)\},\qquad
 V_n=|\mathcal C_0\cap B(n)|.
\]

\begin{theorem}\label{thm:volume}
For each fixed \(u>0\), uniformly in \(n\ge1\),
\begin{equation}\label{eq:sharp-volume}
 \PP\big(|\mathcal C_0|\ge uM(n)\big)
 \asymp\EE\big[1-e^{-|\mathcal C_0|/(uM(n))}\big]\asymp\pi(n).
\end{equation}
With \(a,\kappa\) as in \eqref{eq:qm}, for all \(n\ge1\) and \(\lambda\ge1\),
\begin{equation}\label{eq:sharp-conditional}
 \begin{aligned}
 \PP(V_n>\lambda M(n)\mid A_n)&\le C\exp\big(-c\lambda^{3/a}\big),\\
 \PP(U_n<M(n)/\lambda\mid A_n)&\le C\exp\big(-c\lambda^{1/(2-\kappa)}\big).
 \end{aligned}
\end{equation}
In particular, for each \(q\in\mathbb R\),
\begin{equation}\label{eq:sharp-moments}
 \EE[U_n^q\mid A_n]\asymp\EE[V_n^q\mid A_n]\asymp M(n)^q .
\end{equation}
\end{theorem}

These estimates do not require the existence of critical exponents.
If one assumes in addition that \(\pi(n)=n^{-\rho+o(1)}\), they give
\[
\tau(x)=|x|^{-2\rho+o(1)},\qquad
 \PP(|\mathcal C_0|\ge t)=t^{-\rho/(3-\rho)+o(1)}.
\]
Conversely, the existence of either of the latter two exponents
implies that of \(\rho\). In the usual notation this gives
\(1+\eta=2\rho\) and \(1/\delta=\rho/(3-\rho)\). We give the
corresponding statements for upper and lower limits at the
\hyperlink{critical-exponents}{end of Section~\ref*{sec:volume}}.
Whether \(\rho\) exists remains open. Scaling theory predicts
\(\rho=\beta/\nu\)~\cite{deng}, where \(\beta\) and \(\nu\) are
the order-parameter and correlation-length exponents. The numerical
estimate of Wang et al.~\cite{wang} is \(\beta/\nu=0.47705(15)\).

\paragraph{Related work.}
In two dimensions Kesten~\cite{kescrit} established scaling
relations between the one-arm, two-point and cluster-size exponents.
See also~\cite{kesscale} for the near-critical theory.
In general dimension Tasaki~\cite[Corollary~4.1]{tasaki} proved
the hyperscaling inequality \(2\rho\le d-2+\eta\), in our notation,
assuming the exponents exist. He gave a sufficient condition for
equality in terms of the probability that two long arms belong to
the same cluster. We verify this condition for \(d=3\) in
Remark~\ref{rem:tasaki}.

Borgs, Chayes, Kesten and Spencer~\cite[Theorem~3.4]{bcks}
obtained finite-scale estimates under two hypotheses.
In dimension three their estimates read
\[
 \sup_{|x|\ge2n}\tau(x)\asymp\pi(n)^2,\qquad
 \PP\big(|\mathcal C_0|\ge (2n)^3\pi(n)\big)\asymp\pi(n).
\]
Their two hypotheses are that \(\pi(r)/\pi(R)\le C(R/r)^a\) for some \(a<3/2\)
and all \(1\le r\le R\), and that the probability of crossing
\([0,n]\times[0,3n]^2\) in the first direction is uniformly bounded
away from one. We obtain the first hypothesis with \(a<1\)
and dispense with the second. The pointwise lower bound in
\eqref{eq:sharp-pair} is important for the applications in
Section~\ref{sec:iic}.

Kiss~\cite[Theorem~1.4]{kiss} obtained a large deviation bound for
the volume of the largest cluster in a box under two assumptions
on arm probabilities, both of which follow in dimension three
from \eqref{eq:qm} and \eqref{eq:qm-three}. The upper tail in
\eqref{eq:sharp-conditional} concerns the cluster of the origin
conditioned to reach the boundary of the box.

Kozma and Nitzan~\cite[Theorem~6]{kn} reduced the question of
the absence of an infinite cluster at \(p_c\) to a connection
inequality on finite graphs. Its proof~\cite{br,leder} established
that \(\pi(n)\to0\). Wu and Yang~\cite{wuyang} gave another proof.
Pei~\cite{pei} showed that \(\pi(n)\le\exp(-c\log^*n)\), where
\(\log^*\) denotes the iterated logarithm. Feng~\cite[Theorem~1]{feng}
proved polynomial decay. See also Demin~\cite{demin}, as discussed
in \cite[p.~3]{feng}.

In the other direction, the elementary counting bound is
\(\pi(n)\ge c/n\) in dimension three. For the planar version
of this argument see van den Berg and Kesten~\cite[Corollary~3.15]{bk}
and for a refinement using duality see~\cite[Section~5]{kesscale}.
In~\cite{glz} we showed
that \(n\pi(n)\to\infty\). In our companion paper~\cite[Theorem~0.1]{strict}
we prove that for some \(\eps_0>0\),
\begin{equation}\label{eq:strict}
                   \pi(n)\ge c n^{-1+\eps_0}\qquad(n\ge1).
\end{equation}
The input we actually need from that paper is the following estimate,
uniform in the inner radius of the annulus.

\begin{externaltheorem}[{\cite[Theorem~0.2]{strict}}]\label{thm:annulus}
For every \(0<\xi\le1/2\) there exist \(\delta_0=\delta_0(\xi)>0\)
and \(N_*=N_*(\xi)\) such that for each \(K\ge1\), all integers
\(N\ge N_0(K,\xi)\) and all integers \(t\ge1\),
\[
 \max_{1\le k\le N} k^\xi W(t,kt)\le K
 \quad\Longrightarrow\quad W(t,Nt)\ge N^{-1+\delta_0}.
\]
Here \(N_0(K,\xi)=\max\{N_*,\lceil K^{1/\delta_0}\rceil\}\).
\end{externaltheorem}

\paragraph{The incipient infinite cluster and potential theory.}
A principal application of our result is the construction of the
incipient infinite cluster (IIC). In two dimensions
Kesten~\cite[Theorems~3 and~8]{kesiic} constructed the IIC and
showed that its expected volume in \(B(n)\) is of order \(n^2\pi(n)\).
In dimension three we can appeal
to the criterion of Basu and Sapozhnikov~\cite{bs}. This requires
a stronger form of quasi-multiplicativity than \eqref{eq:qm-three},
for connections between arbitrary sets across an annulus.
The local two-point bound in \eqref{eq:sharp-pair} and our estimates
for hitting a path give precisely this extension. In particular,
conditioning on \(0\conn z\) as \(|z|\to\infty\) gives the same
limiting law as conditioning on \(A_R\) as \(R\to\infty\).

The former convergence also gives \(\tau(z-x)/\tau(z)\to1\)
for each fixed \(x\). A result of Zhenhao Cai and the authors of this work~\cite[Corollary~A.7]{cglz}
then yields the existence of the percolation capacity
\(\operatorname{pCap}(A)=\lim_{|z|\to\infty}\PP(A\conn z)/\tau(z)\)
for every nonempty finite set \(A\). This notion of capacity was
introduced by Asselah, Schapira and Sousi~\cite{ass} for critical
percolation in high dimensions. Our estimates further show
that this capacity is comparable to the reciprocal of the minimum
energy of a probability measure on \(A\) for the kernel \(\pi(|x-y|)\).
We sketch both applications in Section~\ref{sec:iic}.

\paragraph{Outline of the proof.}
Fix \(0<a<1\). We call \(n\) an \(a\)-record if
\[n^a\pi(n)=\max_{1\le j\le n}j^a\pi(j).\] At such a radius,
\(\sum_{j=0}^n\pi(j)\le C_a n\pi(n)\). This is the estimate
which allows us to compare the probability of hitting a path
with a sum of two-point functions along it.

At a record we first find at least \(cn^3\) displacements
\(y\in B(n)\) for which \(\tau_{8n}(y)\ge c\pi(n)^2\).
The starting point is a path meeting few clusters that reach
the boundary of a larger box. Many marks on the path must
then belong to the same cluster. Moving one endpoint of a
connected pair along a second path and using reflections in the
coordinate planes gives the required number of distinct
displacements (Section~\ref{sec:record}).

The main difficulty is to extend this lower bound to every \(x\in B(2n)\), at the expense of enlarging the box. To this end we
introduce a third vertex \(u\). By Gladkov's inequality (see \eqref{three}) and
Cauchy--Schwarz,
\[
 \sum_{u\in B(2n)}\PP(0\conn u,\,u\conn x)
 \le \sqrt{8\,\tau(x)}\,\chi(4n)
 \le C_a n^3\pi(n)^2\sqrt{\tau(x)}
 \qquad(|x|\le2n).
\]
It thus suffices to obtain a lower bound of order \(\pi(n)^3\)
on average over \(u\). Applying Harris-FKG inequality to the
two connections separately would count the arm from \(u\) twice.

We explore this arm first. By a variant of Feng's comparison
(Lemma~\ref{attach}), both endpoints can be joined to the arm
at a cost given by the product of two hitting probabilities in
fresh bonds. For two marks \(u+w,u+w'\) on the arm we are led
to compare the two-point function at \(y=u+w\) and at
\(y+w'-w-x\). A set of positive density may be disjoint from its
translate. We decompose the translation into a bounded number of
random steps and a bounded deterministic remainder. The law of
each step is dominated by a constant times a mixture of images
of a uniform mark under lattice symmetries. Averaging over the
starting displacement allows us to control the loss at each step
even though the sum of the steps is prescribed.

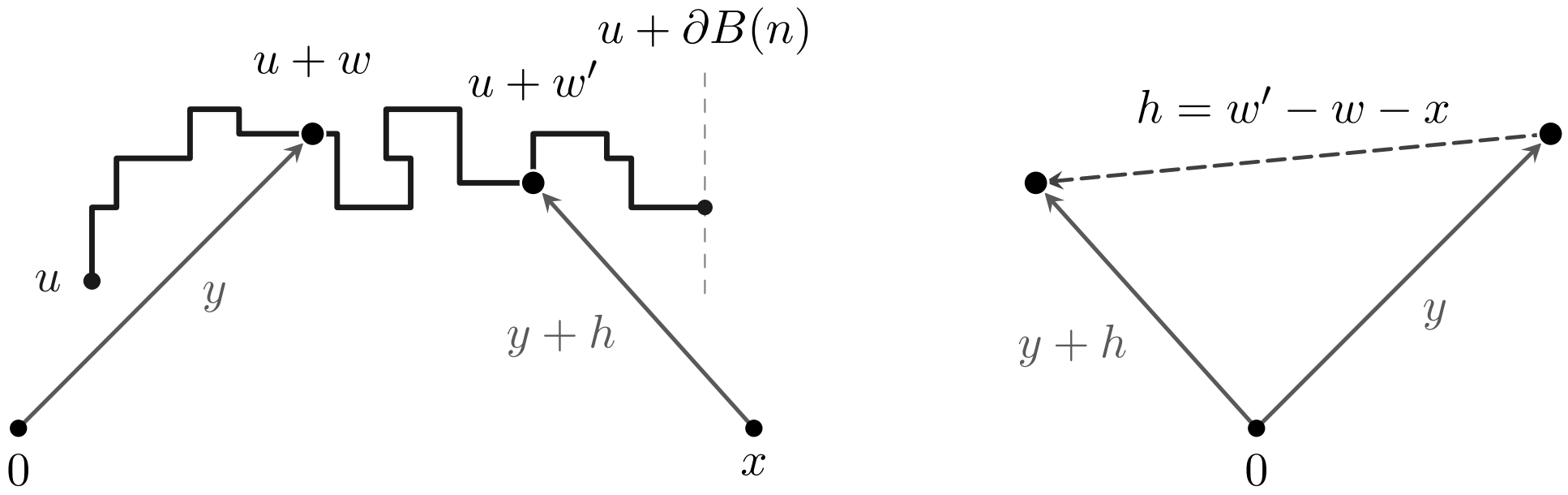
\begin{figure}[!ht]
\centering
\begin{tikzpicture}[x=1cm,y=1cm,>=stealth,line cap=round,line join=round,
    every node/.style={font=\small},
    arm/.style={draw=armblue,line width=1.3pt},
    armmark/.style={draw=white,fill=armorange,line width=.6pt},
    vector/.style={->,draw=armteal,line width=.95pt,shorten >=3pt},
    shiftvector/.style={->,draw=black!75,line width=.9pt,shorten >=2pt,
                        dash pattern=on 4pt off 2.2pt}]
 \definecolor{armblue}{gray}{0.10}
 \definecolor{armorange}{gray}{0.00}
 \definecolor{armteal}{gray}{0.35}
 \coordinate (O) at (0,0);
 \coordinate (X) at (6,0);
 \coordinate (U) at (.6,1.2);
 \coordinate (A) at (2.4,2.4);
 \coordinate (B) at (4.2,2);
 \draw[black!50,thin,dashed] (5.6,1.1)--(5.6,2.9)
     node[above,text=black] {\(u+\partial B(n)\)};
 \draw[arm] (U)--(.6,1.8)--(.8,1.8)--(.8,2.2)--(1.4,2.2)
    --(1.4,2.6)--(1.8,2.6)--(1.8,2.4)--(A)
    --(2.6,2.4)--(2.6,1.8)--(3.2,1.8)--(3.2,2.2)
    --(3,2.2)--(3,2.6)--(3.6,2.6)--(3.6,2)--(B)
    --(4.2,2.4)--(4.8,2.4)--(4.8,2.2)--(5,2.2)
    --(5,1.8)--(5.6,1.8);
 \draw[vector] (O)--node[pos=.56,below right,text=armteal] {\(y\)} (A);
 \draw[vector] (X)--node[pos=.54,below left,text=armteal] {\(y+h\)} (B);
 \fill (O) circle (2pt) node[below=2pt] {\(0\)};
 \fill (X) circle (2pt) node[below=2pt] {\(x\)};
 \fill[armblue] (U) circle (2pt) node[left=3pt] {\(u\)};
 \fill[armblue] (5.6,1.8) circle (1.8pt);
 \path[armmark] (A) circle (2.9pt);
 \path[armmark] (B) circle (2.9pt);
 \node[above=9pt,text=armorange] at (A) {\(u+w\)};
 \node[above=15pt,text=armorange] at (B) {\(u+w'\)};
 \begin{scope}[shift={(10.1,0)}]
  \coordinate (P) at (2.4,2.4);
  \coordinate (Q) at (-1.8,2);
  \draw[vector] (0,0)--node[midway,below right,text=armteal] {\(y\)} (P);
  \draw[vector] (0,0)--node[midway,below left,text=armteal] {\(y+h\)} (Q);
  \draw[shiftvector] (P)--node[midway,above=3pt] {\(h=w'-w-x\)} (Q);
  \fill (0,0) circle (2pt) node[below=2pt] {\(0\)};
  \path[armmark] (P) circle (2.9pt);
  \path[armmark] (Q) circle (2.9pt);
 \end{scope}
\end{tikzpicture}
\caption{The arrows give the displacements \(y=u+w\) and \(y+h=u+w'-x\)
to two marks on the same arm. For fixed \(x,w,w'\), the shift \(h\) does not depend on \(u\).}
\label{fig:prescribed-x}
\end{figure}

At each record \(n\) this gives the two-point estimate and,
for \(R\ge2n\), the comparison \(W(n,R)\asymp\pi(R)/\pi(n)\).
If there is no further record in \((n,Nn]\), then
\(W(n,kn)\le C_a k^{-a}\) for \(1\le k\le N\).
For \(a\) sufficiently close to one, Theorem~\ref{thm:annulus}
with \(\xi=1/2\) rules this out for large \(N\). This completes
the proof of Theorem~\ref{thm:qm} in Section~\ref{sec:general}.

For the upper tail in Theorem~\ref{thm:volume} we estimate
the moments by taking disjoint arms from the vertices in a
given list, each arm running a third of the distance to the
nearest other vertex. For the lower tail we mark vertices
independently with probability \(1-e^{-1/M(r)}\). On a given arm
we choose \(k\asymp n/r\) pieces in disjoint boxes. In fresh
bonds each piece reaches a mark in its box with probability
bounded away from zero.
This gives a bound on the conditional Laplace transform of \(U_n\)
(Section~\ref{sec:volume}). In Section~\ref{sec:iic} we sketch
applications to the incipient infinite cluster and to percolation
capacity.

\medskip
\noindent\textbf{Acknowledgements.}
H.G. acknowledges support from NSFC (grant 1013126B).
X.L. and Y.Z. acknowledge support from the Beijing Natural
Science Foundation (grant JQ26001), the National Key R\&D
Program of China (grant 2021YFA1002700) and NSFC (grant 12631006).

\medskip
\noindent\textbf{Statement on the use of AI.}
The authors used commercial large language models to explore
proofs and to draft and revise the manuscript. A substantial part
of the work involved identifying the main ideas in the proposed
arguments and reconstructing the proofs. The authors are responsible
for the entire contents of the paper.

\section{Connections to a path}\label{sec:tools}

Let \(\PP_U\) denote critical percolation in \(U\) with free
boundary conditions. We write \(A\conn D\) in \(U\) if an open
path in \(U\), possibly of length zero, joins \(A\) to \(D\). Put
\(\tau_U(x,y)=\PP_U(x\conn y)\), with \(\tau_U(x,y)=0\)
if either vertex lies outside \(U\). Thus
\(\tau_s(x)=\tau_{B(s)}(0,x)\). We use the convention \(\pi(0)=1\).

We use BK \cite{bk} for disjoint occurrence of increasing events
and Harris-FKG inequality \cite{harris} for positive association.
Both extend to the full lattice by exhaustion.
For distinct vertices \(x,y,z\), Gladkov's inequality \cite[Theorem~6.2, (13)]{gladkov} gives
\begin{equation}\label{three}
 \PP_U(x\conn y,\ y\conn z)^2
 \le 8\,\tau_U(x,y)\tau_U(y,z)\tau_U(z,x).
\end{equation}

For \(v\ne0\), the initial segments of a connection from each end
to radius \(|v|/3\) lie in disjoint boxes. Independence gives
\(
 \tau(v)\le \pi(|v|/3)^2,
\)
which also holds at \(v=0\). For \(T\subseteq U\subseteq\ZZ^3\),
\begin{equation}\label{tree}
 \PP_U(x\conn y,\ y\conn T)
 \le \big(\PP_U(x\conn T)+\PP_U(y\conn T)\big)\pi(|x-y|/3).
\end{equation}
For \(x=y\) use \(\pi(0)=1\). Otherwise, on the event on the
left, take open paths in \(U\) joining \(x\) to \(y\) and \(y\)
to some \(z\in T\). Delete cycles from their union to obtain a tree.
In this tree, follow the path from \(z\) until it first meets the
path from \(x\) to \(y\), say at \(b\). The three branches from
\(b\) to \(x,y,z\) share no edges. We allow branches of length zero.

Since \(|x-y|\le|x-b|+|y-b|\), at least one of the first two
branches reaches distance \(|x-y|/2\) from its endpoint. If this
is the branch from \(x\), stop it at radius \(|x-y|/3\) about \(x\).
The other two branches still connect \(y\) to \(T\). Thus we
have disjoint occurrence of this arm and \(\{y\conn T\}\).
BK bounds its probability by \(\pi(|x-y|/3)\PP_U(y\conn T)\).
Interchanging \(x,y\) and adding the two bounds gives \eqref{tree}.

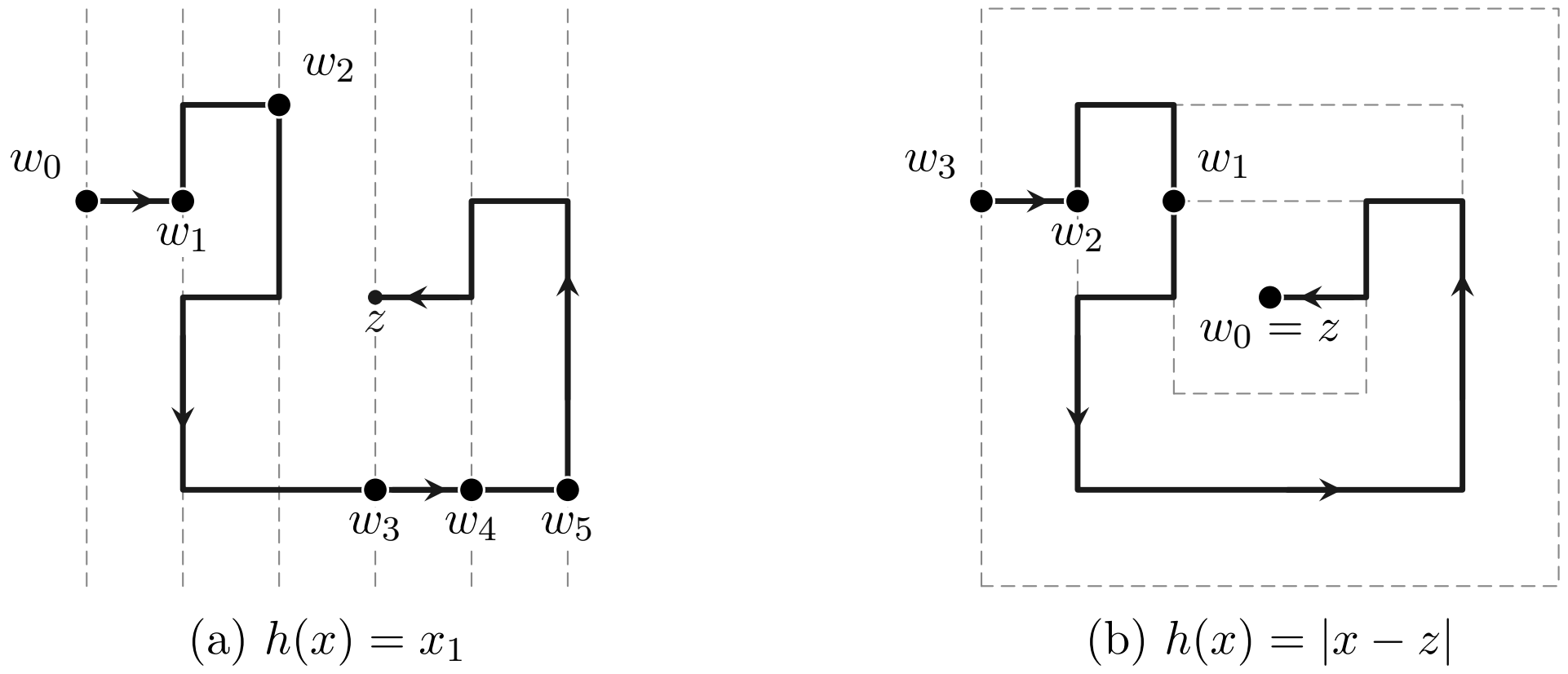
\begin{figure}[!ht]
\centering
\begin{tikzpicture}[x=.78cm,y=.78cm,>=stealth,
    every node/.style={font=\small},line join=round,line cap=round,
    levelset/.style={sea!72,thin,dash pattern=on 3pt off 2pt},
    walk/.style={ink,line width=1.3pt},
    first/.style={draw=white,fill=warm,line width=.6pt},
    lab/.style={text=warm,fill=white,inner sep=1.1pt}]
 \foreach \offset in {0,9.3}{
  \begin{scope}[shift={(\offset,0)}]
   \ifdim\offset pt=0pt
    \foreach \k in {0,...,5}{
     \draw[levelset] (\k,-3)--(\k,3);
    }
   \else
    \foreach \k in {1,2,3}{
     \draw[levelset] (3-\k,-\k) rectangle (3+\k,\k);
    }
   \fi
   \draw[walk] (0,1)--(1,1)--(1,2)--(2,2)--(2,0)--(1,0)
     --(1,-2)--(5,-2)--(5,1)--(4,1)--(4,0)--(3,0);
   \draw[walk,->] (.2,1)--(.71,1);
   \draw[walk,->] (1,-.4)--(1,-1.38);
   \draw[walk,->] (3.18,-2)--(3.75,-2);
   \draw[walk,->] (5,-1.06)--(5,.25);
   \draw[walk,->] (3.86,0)--(3.3,0);
   \ifdim\offset pt=0pt
    \foreach \i/\x/\y/\pos in {0/0/1/above left,1/1/1/below,2/2/2/above right,
                                3/3/-2/below,4/4/-2/below,5/5/-2/below}{
     \path[first] (\x,\y) circle (2.9pt);
     \node[lab,\pos=4pt] at (\x,\y) {\(w_{\i}\)};
    }
    \fill[ink] (3,0) circle (1.7pt) node[below=2pt,fill=white,inner sep=1pt] {\(z\)};
    \node at (2.5,-3.58) {(a) \(h(x)=x_1\)};
   \else
    \foreach \i/\x/\y/\pos in {3/0/1/above left,2/1/1/below,1/2/1/above right}{
     \path[first] (\x,\y) circle (2.9pt);
     \node[lab,\pos=4pt] at (\x,\y) {\(w_{\i}\)};
    }
    \path[first] (3,0) circle (2.9pt);
    \node[lab,below=4pt] at (3,0) {\(w_0=z\)};
    \node at (3,-3.58) {(b) \(h(x)=|x-z|\)};
   \fi
  \end{scope}
 }
\end{tikzpicture}
\caption{Dots mark first visits on the path from \((0,1,0)\) to \(z=(3,0,0)\).}
\label{fig:marks}
\end{figure}

\paragraph{Hitting a marked path.}
Let \(h(x)\) be a coordinate of \(x\) or its distance to a fixed
vertex. For each level \(i\) visited by \(\gamma=(\gamma_k)\), let \(w_i\) mark
the first visit (Figure~\ref{fig:marks}). Since \(h\) is \(1\)-Lipschitz,
\[
 w_i=\gamma_{\min\{k:\,h(\gamma_k)=i\}},\qquad
 |w_i-w_j|\ge|h(w_i)-h(w_j)|=|i-j|.
\]

Write
\[
 S(n)=\sum_{j=0}^n\pi(j).
\]
For any set \(J\) of \(k\ge1\) indices and any fixed \(i\),
\begin{equation}\label{levels}
 \sum_{j\in J}\pi(|w_i-w_j|/3)
 \le \sum_{j\in J}\pi(|i-j|/3)\le 6S(k).
\end{equation}
Indeed, \(\lfloor |i-j|/3\rfloor=t\) requires
\(j=i\pm(3t+s)\) with \(s=0,1,2\). Each \(t\) occurs at most
six times, so monotonicity bounds the sum by
\(6\sum_{t=0}^{k-1}\pi(t)\).

For marks \(w_0,\ldots,w_n\) in \(U\), set
\[
 X=\sum_{i=0}^n\ind_{\{z\conn w_i\text{ in }U\}},\qquad
 \EE X=\sum_{i=0}^n\tau_U(z,w_i).
\]
The square counts ordered pairs of marks reached from \(z\).
Their paths may share bonds, but
\[
 \{z\conn w_i,\ z\conn w_j\}
 =\{w_i\conn w_j,\ w_j\conn z\}.
\]
Apply \eqref{tree} with \(T=\{z\}\) and use
\(|w_i-w_j|\ge |i-j|\) to get
\[
 \begin{aligned}
 \EE X^2
 &\le\sum_{i,j=0}^n
   \big(\tau_U(z,w_i)+\tau_U(z,w_j)\big)\pi(|i-j|/3)\\
 &=2\sum_{i=0}^n \tau_U(z,w_i)\sum_{j=0}^n \pi(|i-j|/3)
 \le 12 S(n)\EE X .
 \end{aligned}
\]
Here \(\lfloor|i-j|/3\rfloor\le n\) and each value occurs
at most six times for fixed \(i\). If \(\EE X>0\), Cauchy--Schwarz gives
\[
 \PP_U(X>0)\ge\frac{(\EE X)^2}{\EE X^2}
 \ge\frac{\EE X}{12S(n)}.
\]
Thus, also when \(\EE X=0\),
\begin{equation}\label{hit}
 \PP_U(z\conn\{w_0,\ldots,w_n\})
 \ge \frac{1}{12S(n)}\sum_{i=0}^n\tau_U(z,w_i).
\end{equation}
For fixed \(A\ge1\) and all \(n\ge1\) we will also use
\begin{equation}\label{sums}
 \sum_{v\in B(An)}\pi(|v|/3)\le C_A n^2 S(n),\qquad
 \chi(An)\le C_A n S(n)^2 .
\end{equation}
Each shell \(\lfloor |v|/3\rfloor=j\) contains at most
\(C(j+1)^2\) points. Grouping the radii in blocks of \(n+1\)
and using monotonicity gives \(S(An)\le\lceil A\rceil S(n)\).
This proves the first bound. For the second, use
\(\tau(v)\le\pi(|v|/3)^2\) and \((j+1)\pi(j)\le S(j)\) to get
\[
 \chi(An)\le C\sum_{j=0}^{\lfloor An/3\rfloor}
       \big((j+1)\pi(j)\big)^2\le C_A n S(n)^2 .
\]

\paragraph{Sharing an open arm.}
Choosing an open arm can reveal bonds off the path. Feng's
exploration \cite[Section~2]{feng} lets us estimate attachment to
that arm using \eqref{hit} in a fresh configuration.

Let \(G\) be a finite loopless graph with independent bonds
of parameters in \([0,1]\). Fix a nonempty target \(A\) and a source \(o\notin A\).
Replace each vertex \(x\) by a chain \(I_x\) of always open bonds.
Attach the incident bonds at distinct points of \(I_x\), keeping
their parameters. At unused, distinct points attach a source leaf
\(o_*\) at \(o\), a terminal leaf at each vertex of \(A\), and a
test leaf \(x^*\) at every \(x\), all by always open bonds.
The resulting graph \(\widehat G\) is simple, has maximum degree
at most three and preserves all connections in \(G\). Write \(A'\)
for the terminal leaves and \(T^*=\{x^*:x\in T\}\) for
\(T\subseteq V(G)\).

Set \(\Gamma=\varnothing\) if \(o\nconn A\). On \(\{o\conn A\}\),
start at \(v_0=o_*\). At \(v_i\notin A'\), delete the visited
vertices to form \(\widehat G_i=\widehat G\setminus\{v_0,\ldots,v_i\}\).
Choose \(v_{i+1}\) uniformly from
\[
 \{w\in V(\widehat G_i):v_iw\text{ is open in }\widehat G,\
                    w\conn A'\text{ in }\widehat G_i\}.
\]
Each step preserves an open continuation. There are at most two
choices, since the source is a leaf and every later vertex has
used one incident bond. Stop at the first terminal leaf and write
\(\Gamma\) for the resulting path. We include the random choices in \(\PP_G\).

For fixed \(\gamma\), define the probability of hitting its
projection in fresh bonds by
\[
 p_\gamma(T)=\PP_G\big(T\conn\{x:\gamma\cap I_x\ne\varnothing\}\big),
 \qquad p_\gamma(x)=p_\gamma(\{x\}).
\]

\begin{lemma}\label{attach}
  For every nonempty \(\gamma\) with \(\PP_G(\Gamma=\gamma)>0\),
  every \(T\subseteq V(G)\) and all \(x,y\in V(G)\),
  \begin{align}
    \PP_G(o\nconn T\mid\Gamma=\gamma)
    &\le (1-p_\gamma(T))^{1/3}, \label{miss}\\
    \PP_G(o\conn x,\ o\conn y\mid\Gamma=\gamma)
    &\ge \tfrac1{36}p_\gamma(x)p_\gamma(y). \label{both}
  \end{align}
\end{lemma}
\begin{proof}
  Apply \cite[Section~2, proof of Theorem~2 given Proposition~1]{feng}
  to \(T^*\) to get \eqref{miss}. To identify the hitting probability,
  delete the bonds of \(\gamma\) from \(\widehat G\) to form \(G'\)
  and let \(S\) be the vertices of \(\gamma\) except its terminal leaf.
  If a path \((u_0,\ldots,u_\ell)\) from \(T^*\) hits \(\gamma\), put
  \(k=\min\{j:u_j\in\gamma\}\). Then \(u_k\in S\), since the last
  vertex of \(\gamma\) is a leaf, and the segment up to \(u_k\)
  uses no bond of \(\gamma\). Thus \(T^*\conn S\) in \(G'\)
  has probability \(p_\gamma(T)\) under the product law.
  Given \(\Gamma=\gamma\), this event is equivalent to \(o\conn T\).

  By \cite[Lemmas~1--2]{feng}, the conditional bond law in \(G'\)
  given \(\Gamma=\gamma\) is obtained as follows. Start with the
  product law on \(G'\), color \(A'\) red and independently color
  each vertex of \(S\) red or blue with equal probability. Condition
  on no red vertex being connected to a blue one. Denote the joint
  law of bonds and colors by \(\mathbb Q_\gamma\).

  Let \(R_x\) be the event that \(x^*\) reaches
  a red vertex of \(S\) in \(G'\). Given the bonds, the vertices
  of \(S\) in a single cluster must all have the same color.
  If the cluster meets \(A'\), that color is red. Otherwise the
  two monochromatic assignments have equal weight
  \cite[Lemma~2]{feng}. Thus a cluster meeting \(S\) is red with
  probability at least \(1/2\), and \eqref{miss} gives
  \begin{equation}\label{att:red-hit}
    \mathbb Q_\gamma(R_x)
    \ge \tfrac12\bigl[1-(1-p_\gamma(x))^{1/3}\bigr]
    \ge \tfrac16 p_\gamma(x).
  \end{equation}

  To compare two red events, use the construction in
  \cite[proof of Proposition~2]{feng}. Under the product law on
  \(G'\), join each vertex of \(S\) to two new vertices
  \(r_*,b_*\) by independent bonds of parameter \(u\in(0,1)\).
  Condition on \(A'\cup\{r_*\}\nconn b_*\). At each vertex of
  \(S\) at most one new bond can be open.

  A single open bond to \(r_*\) or \(b_*\) assigns red or blue,
  respectively, each with weight \(u(1-u)\) before conditioning.
  Leaving both closed has relative weight
  \[
    \frac{(1-u)^2}{u(1-u)}=\frac{1-u}{u}\longrightarrow0
    \qquad(u\uparrow1).
  \]
  The graph is finite and the all-red choice is always allowed.
  When every vertex receives a color, the separation condition
  is exactly the absence of red-to-blue connections in \(G'\).
  The limiting law is therefore \(\mathbb Q_\gamma\).
  Under the separation condition, a simple open path from \(x^*\)
  to \(r_*\) cannot visit \(b_*\), so it stays in \(G'\) up to its
  last step. Thus the indicators of \(x^*\conn r_*\) and
  \(y^*\conn r_*\) converge jointly in law to
  \(\ind_{R_x},\ind_{R_y}\).

  Both tests are increasing functions of the open bonds reachable
  from \(A'\cup\{r_*\}\). By \cite[Theorem~2.1]{bkhk} they are
  positively correlated under the separation condition, with
  deterministic bonds allowed by continuity. Passing to the limit,
  \[
    \mathbb Q_\gamma(R_x\cap R_y)
    \ge \mathbb Q_\gamma(R_x)\mathbb Q_\gamma(R_y)
    \ge \tfrac1{36}p_\gamma(x)p_\gamma(y).
  \]
  Restoring \(\gamma\) connects both vertices to \(o\) on
  \(R_x\cap R_y\), proving \eqref{both}.
\end{proof}

Suppose \(\PP_G(o\conn A)>0\) and every simple path from
\(o\) to \(A\) is hit from \(T\) in fresh bonds with probability
at least \(p\). Erasing loops and stopping at \(A\) in the
projection gives \(p_\gamma(T)\ge p\). Averaging \eqref{miss}
recovers Feng's comparison \cite[Theorem~2]{feng},
\begin{equation}\label{uniform}
  \PP_G(o\conn T\mid o\conn A)
  \ge 1-(1-p)^{1/3}\ge p/3.
\end{equation}

\section{Many good displacements at a record}\label{sec:record}

For \(0<a<1\), call \(R\) an \(a\)-record if
\(j^a\pi(j)\le R^a\pi(R)\) for \(1\le j\le R\).
For \(1\le k\le R\),
\begin{equation}\label{record-small}
 S(k)\le 1+R^a\pi(R)\sum_{j=1}^k j^{-a}
       \le C_a R\pi(R)\left(\frac{k}{R}\right)^{1-a}.
\end{equation}
Here \(R^a\pi(R)\ge\pi(1)\) and
\(\sum_{j=1}^k j^{-a}\le C_a k^{1-a}\).

Taking \(k=R\) and applying the record inequality at
\(\lfloor t/3\rfloor\) gives, for fixed \(A\ge1\),
\begin{equation}\label{record}
 \frac{S(R)}{R\pi(R)}\le C_a,\qquad
 \pi(t/3)\le C_{a,A}\pi(R)\left(\frac{R}{1+t}\right)^a
 \quad(0\le t\le AR).
\end{equation}
For \(t<3\) use \(R^a\pi(R)\ge\pi(1)\). For \(t>3R\) use
\(\pi(t/3)\le \pi(R)\) and \(1+t\le(A+1)R\).

\begin{proposition}\label{density}
For every sufficiently large \(a\)-record \(R\), at least
\(cR^3\) vectors \(v\in B(R)\) satisfy \(\tau_{8R}(v)\ge c\pi(R)^2\),
where \(c>0\) depends only on \(a\).
\end{proposition}

We first find one pair of marks \(x_i,x_j\) with
\(|x_i-x_j|\asymp R\) and \(\tau_R(x_i-x_j)\ge c\pi(R)^2\).
We then move one endpoint along a shorter path, pairing each
move with a reflection so we can count distinct displacements.

\hypertarget{symmetries}{}A \emph{signed permutation} \(g\) has
\((gx)_i=\varepsilon_i x_{\sigma(i)}\), where \(\sigma\) permutes
\(1,2,3\) and \(\varepsilon_i\in\{-1,1\}\). It preserves bonds and
boxes centered at the origin, so
\(\tau_{gU}(gx,gy)=\tau_U(x,y)\) and \(\tau_s(gx)=\tau_s(x)\).
For \(k=1,2,3\), let \(g_k\) interchange coordinates \(1\) and \(k\)
and let \(\mathcal R_k x=x-2x_ke_k\) change the sign of coordinate
\(k\), where \(e_k\) is the \(k\)-th coordinate vector. Then
\[
 g_k x-\mathcal R_k g_k x=2(g_k x)_k e_k=2x_1e_k.
\]

To bound the expected number of clusters joining a path in \(B(m)\)
to \(\partial B(s)\), BK reduces the problem to finding a path
that misses this boundary with positive probability in fresh bonds.
By \eqref{uniform} it suffices to choose \(m<s\) with
\(\pi(s)\le\pi(m)/2\).

\begin{lemma}\label{gap}
Put \(\av(n)=S(n-1)/n\). For a constant \(c>0\),
\[
 \pi(n)\le (1-c)\av(n),\qquad
 \av(N)\le C(n/N)^c\av(n)\quad(N\ge n\ge1).
\]
\end{lemma}
\begin{proof}
Take \(n\) large and put \(b=\lfloor n/10\rfloor\) and \(m=\lfloor b/300\rfloor\).
Fix an integer \(h\) and vertices \(z_0,\ldots,z_m\in\ZZ^3\)
such that
\[
 2b\le h\le8b,\qquad
 |z_i-z_j|\ge|i-j|\quad(0\le i,j\le m).
\]
For each \(i\), prescribe a quarter-face \(F_i\) of \(z_i+B(h)\).
For instance,
\[
 F_i=z_i+\big(\{h\}\times[0,h]^2\big).
\]
There are \(3\cdot2\cdot2^2=24\) choices. Fix one coordinate
at \(h\) or \(-h\) and choose \([0,h]\) or \([-h,0]\) for each
of the other two, including the shared endpoints. In a single
bond configuration set
\begin{equation}\label{all-miss}
 D=\bigcap_{i=0}^m
   \{z_i\nconn F_i\text{ in }z_i+B(h)\}.
\end{equation}
By Feng's block argument \cite[Lemmas~7--9 and proof of Proposition~3]{feng}
with \(r=b\) and \(R=m\), for all large \(n\) we can choose
\(h,(z_i),(F_i)\) so that
\begin{equation}\label{block-miss}
 \PP(D)\ge c_0>0.
\end{equation}
Indeed, if not, the supremum of \(\PP(D)\) over all choices
of \(h,(z_i),(F_i)\) would tend to zero along a subsequence.
This is all that is needed from Lemma~6 of \cite{feng} in the
proofs of Lemmas~7 and~9 there. Since \(13m\le2b\), the same
block argument would give percolation at some \(p<p_c\).

For this choice, let
\[
 E_i=\{z_i\conn z_i+\partial B(h)\},\qquad
 Y=\sum_{i=0}^m\ind_{E_i},\qquad \EE Y=(m+1)\pi(h).
\]
We prove
\begin{equation}\label{block}
 \Var Y\ge c_1(\EE Y)^2.
\end{equation}
The event \(D\) need not force \(Y=0\). To exclude \(E_i\), we
use all \(24\) quarter-faces at \(z_i\). Fix \(i\). For a decreasing
event \(F\), Harris-FKG inequality gives
\[
 \Delta_i(F):=\PP(F)-\PP(F\mid E_i)\ge0 .
\]
If \(F,G\) are decreasing, so is \(F\cup G\), whence
\[
 \Delta_i(F\cap G)
 =\Delta_i(F)+\Delta_i(G)-\Delta_i(F\cup G)
 \le\Delta_i(F)+\Delta_i(G).
\]

Recall the \hyperlink{symmetries}{signed permutations} above.
Exchange the fixed coordinate of \(F_i-z_i\) with
the first and change signs to obtain \(\{h\}\times[0,h]^2\).
Map this quarter to each of the \(24\) choices above.
For every resulting \(g\), apply
\[
                      x\longmapsto z_i+g(x-z_i)
\]
to the entire event \(D\), including the other centers and their
targets. The images \(D_1,\ldots,D_{24}\) have the same probability
and the same \(\Delta_i\) as \(D\), since \(E_i\) is invariant.
On \(\bigcap_j D_j\), the point \(z_i\) misses all \(24\)
quarter-faces. They cover \(z_i+\partial B(h)\), so the
intersection has conditional probability zero given \(E_i\).
The events \(D_j\) are decreasing in the same configuration.
Harris-FKG inequality and the preceding subadditivity therefore give
\[
 \PP(D)^{24}
 \le\PP\Big(\bigcap_{j=1}^{24}D_j\Big)
 =\Delta_i\Big(\bigcap_{j=1}^{24}D_j\Big)
 \le24\Delta_i(D).
\]
This is Feng's symmetry argument \cite[Lemma~6]{feng}.
Multiplying by \(\PP(E_i)\), summing over \(i\) and applying
Cauchy--Schwarz as in \cite{wuyang} gives
\[
 \begin{aligned}
 c_0^{24}\EE Y
 &\le 24\sum_{i=0}^m\big(\PP(D)\PP(E_i)-\PP(D\cap E_i)\big)\\
 &=24\,\EE[\ind_D(\EE Y-Y)]\le24\sqrt{\PP(D)\Var Y}\le24\sqrt{\Var Y}.
 \end{aligned}
\]
Squaring proves \eqref{block}.

To bound \(\Var Y\) from above, we estimate \(\PP(E_i\cap E_j)\)
in two ways. Put \(t=\lfloor |i-j|/3\rfloor\), so that
\(t\le m/3\le h/6\). First suppose \(i\ne j\).

On \(E_i\), the path from \(z_i\) to \(z_i+\partial B(h)\) must
first reach \(z_i+\partial B(t)\). Up to this first visit it uses
only bonds in \(z_i+B(t)\). The same holds for \(z_j\).
Since \(2t<|i-j|\le |z_i-z_j|\), the two boxes of radius \(t\)
are disjoint. Independence therefore gives
\[
 \PP(E_i\cap E_j)
 \le \PP(z_i\conn z_i+\partial B(t))\,
     \PP(z_j\conn z_j+\partial B(t))
 =\pi(t)^2.
\]

For the second bound we keep one arm to radius \(\lfloor h/6\rfloor\).
On \(E_i\cap E_j\), take simple open paths \(\gamma_i,\gamma_j\)
from \(z_i,z_j\) to the boundaries of their respective boxes of
radius \(h\). Follow \(\gamma_i\) to its first visit to
\(z_i+\partial B(t)\) and \(\gamma_j\) to its first visit to
\(z_j+\partial B(\lfloor h/6\rfloor)\). If these two initial segments are disjoint,
we have the required arms. If they meet, then
\(|z_i-z_j|\le t+\lfloor h/6\rfloor\le h/3\).
Let \(u\) be the first vertex of the full path \(\gamma_j\) visited
along \(\gamma_i\), and let \(y\) be the endpoint of \(\gamma_j\).
The initial segments meet, so \(|u-z_i|\le t\). Thus
\[
 \begin{aligned}
 |u-z_j|&\ge |z_i-z_j|-t\ge 2t,\qquad
 |y-z_i|&\ge h-|z_i-z_j|\ge 2h/3.
 \end{aligned}
\]
Follow \(\gamma_j\) from \(z_j\) to \(u\) for the short arm.
For the long arm, follow \(\gamma_i\) from \(z_i\) to \(u\),
then \(\gamma_j\) from \(u\) to \(y\). These paths share only
\(u\), by the choice of \(u\) and the simplicity of \(\gamma_j\).

In either case the two arms share no bonds. BK gives
\(\pi(t)\pi(h/6)\) as an upper bound for each assignment of the
two radii to \(z_i,z_j\). Summing over the two assignments gives
\[
 \PP(E_i\cap E_j)\le 2\pi(t)\pi(h/6)\le C\pi(t)\av(n),
\]
since \((\lfloor h/6\rfloor+1)\pi(h/6)\le S(n-1)=n\av(n)\)
and \(h\asymp n\).
Both bounds also hold for \(i=j\), since then \(t=0\),
\(\pi(0)=1\) and \(\PP(E_i\cap E_j)=\pi(h)\le\pi(h/6)\).

Since \(\pi(h)\ge\pi(n)\), we obtain
\[
 \begin{aligned}
 \operatorname{Cov}(\ind_{E_i},\ind_{E_j})
 &\le\min\{\pi(t)^2-\pi(n)^2,\ C\av(n)\pi(t)\}
 \le C'\av(n)\big(\pi(t)-\pi(n)\big).
 \end{aligned}
\]
If \(\pi(t)\le2\pi(n)\), factor the first term and use
\(\pi(t)+\pi(n)\le3\av(n)\). Otherwise use
\(\pi(t)\le2(\pi(t)-\pi(n))\) in the second term.

For fixed \(i\) each \(t\) occurs at most six times by the count
in \eqref{levels}. Since \(\pi(t)\ge\pi(n)\) for \(t<n\),
\[
 \begin{aligned}
 \Var Y
&=\sum_{i,j=0}^m\operatorname{Cov}(\ind_{E_i},\ind_{E_j})\\
 &\le 6C'(m+1)\av(n)\sum_{t=0}^{n-1}\big(\pi(t)-\pi(n)\big)\le C n^2\av(n)\big(\av(n)-\pi(n)\big).
 \end{aligned}
\]
By \eqref{block}, \(\Var Y\ge c n^2\pi(n)^2\), since
\(m+1\asymp n\) and \(h\le n\). Comparing the bounds gives
\[
 \pi(n)^2\le C\av(n)\big(\av(n)-\pi(n)\big).
\]
If \(\pi(n)\ge\av(n)/2\), the gap is at least \(\av(n)/(4C)\),
and otherwise at least \(\av(n)/2\). For bounded \(n\) decrease
\(c\), using \(\pi(0)>\pi(n)\). Since
\((n+1)\av(n+1)=n\av(n)+\pi(n)\), iteration gives
\[
 \frac{\av(N)}{\av(n)}
 \le\prod_{j=n+1}^N(1-c/j)\le C(n/N)^c .
 \qedhere
\]
\end{proof}

\begin{lemma}\label{local-marks}
Fix \(0<a<1\) and \(0<\lambda\le1/4\). For every sufficiently
large \(a\)-record \(R\), set \(s=\lfloor\lambda R\rfloor\).
For some integer \(m\) with \(c(a,\lambda)R\le m\le s/10\)
there is a deterministic simple path \(Q\) in \(B(m)\) from
\(0\) to the face \(\{x\in B(m):x_1=m\}\) with marks
\(x_1,\ldots,x_m\) satisfying \((x_i)_1=i\).
In an independent configuration on \(B(s)\), set
\[
 \mathcal A_i=\{x_i\conn\partial B(s)\},\qquad
 N_i=\#\{1\le j\le m:x_i\conn x_j\}.
\]
Then for every \(u>0\),
\[
                  \sum_{i=1}^m \PP(\mathcal A_i,\ N_i<u)\le 7u .
\]
\end{lemma}
\begin{proof}
We need \(m\asymp R\) with \(\av(m)\le C\pi(m)\).
For \(K\ge10\) put
\[
 a'=\frac{1+a}{2},\qquad k=\lfloor s/K\rfloor,\qquad
 m\in\operatorname*{arg\,max}_{1\le j\le k}j^{a'}\pi(j).
\]
By maximality at \(m\) and the record property at \(R\),
\[
 k^{a'}\pi(R)\le k^{a'}\pi(k)\le m^{a'}\pi(m)
 \le m^{a'-a}R^a\pi(R).
\]
Thus \(m/R\ge(k/R)^{a'/(a'-a)}\ge c(a,\lambda,K)\).
Apply \eqref{record-small} at the \(a'\)-record \(m\) and
Lemma~\ref{gap} to get
\[
 \begin{aligned}
 \av(m)&\le \frac{S(m)}{m}\le C_{a'}\pi(m),\\
 \pi(s)&\le\av(s)\le C\left(\frac ms\right)^c\av(m)
 \le C_{a'}K^{-c}\pi(m)\le \pi(m)/2
 \end{aligned}
\]
once \(K\) is large enough.

Among simple paths \(Q\) from \(0\) stopped at their first visit
to \(\partial B(m)\), take
\[
 p=\min_Q\PP_{B(s)}(Q\conn\partial B(s)).
\]
All bonds are fresh, including those of \(Q\).
By \eqref{uniform} with \(A=\partial B(m)\), \(T=\partial B(s)\),
\[
 \tfrac12\le 1-\frac{\pi(s)}{\pi(m)}
 =\PP(0\nconn\partial B(s)\mid 0\conn\partial B(m))
 \le (1-p)^{1/3}.
\]
Thus \(p\le7/8\). Fix a minimizer \(Q=(Q_0,\ldots,Q_\ell)\)
and choose \(k\) with \(|(Q_\ell)_k|=m\). Apply \(g_k\) to \(Q\)
if \((Q_\ell)_k=m\) and \(\mathcal R_1 g_k\) otherwise.
This preserves the minimum and gives \((Q_\ell)_1=m\). Put
\[
 x_i=Q_{\min\{k:\,(Q_k)_1=i\}},\qquad 1\le i\le m.
\]
Then \(|x_i-x_j|\ge|i-j|\). Let \(N\) count the clusters in
\(B(s)\) meeting both \(Q\) and \(\partial B(s)\). On \(N\ge k\)
choose a path to the boundary in each of \(k\) such clusters.
Distinct clusters share no vertices. Thus these paths witness
\(k\) disjoint occurrences of the same event
\(\{Q\conn\partial B(s)\}\), each of probability \(p\). BK gives
\begin{equation}\label{few}
 \PP(N\ge k)\le p^k\le(7/8)^k,\qquad
 \EE N=\sum_{k\ge1}\PP(N\ge k)\le7.
\end{equation}

In a crossing cluster with \(k\) marks, each of its marks has
\(N_i=k\). The cluster therefore contributes \(k\) to the count
if \(k<u\), and zero otherwise. A cluster missing the boundary
contributes zero. Thus by \eqref{few},
\[
 \sum_{i=1}^m\PP(\mathcal A_i,N_i<u)
 =\EE\sum_{i=1}^m\ind_{\mathcal A_i}\ind_{\{N_i<u\}}
 \le u\EE N\le 7u .
 \qedhere
\]
\end{proof}

By \eqref{few}, only a bounded number of clusters meet both
\(Q\) and the boundary on average. On the other hand, the
expected number of marks in these clusters is of order
\(m\pi(R)\), since \(\pi(R)\le\PP(\mathcal A_i)\le\pi(s-m)\le C\pi(R)\).
We use this observation twice, first to find a good displacement
and then to move one of its endpoints.

\begin{proof}[Proof of Proposition~\ref{density}]
Fix a sufficiently large \(a\)-record \(R\).
We follow the notation of Lemma~\ref{local-marks}.
For either choice of scale below, taking \(u=\theta m\pi(R)\) with \(\theta>0\) gives
\[
 \sum_{i=1}^m\PP(\mathcal A_i,N_i<\theta m\pi(R))\le 7\theta m\pi(R).
\]
At most \(m/4\) terms exceed \(28\theta \pi(R)\), so
\begin{equation}\label{bad}
 \PP(\mathcal A_i,\ N_i<\theta m\pi(R))\le28\theta \pi(R)
 \quad\text{for at least }3m/4\text{ indices }i .
\end{equation}

First take \(s=\lfloor R/4\rfloor\). An arm of radius \(R\)
from \(x_i\) must leave \(B(s)\), while reaching \(\partial B(s)\)
requires an arm of radius at least \(s-m\). Since \(s-m\asymp R\),
the record property gives
\[
              \pi(R)\le\PP(\mathcal A_i)\le\pi(s-m)\le C\pi(R) .
\]
Take \(\theta=1/56\) and fix an \(i\) satisfying \eqref{bad}.
Then \(\PP(\mathcal A_i,N_i\ge\theta m\pi(R))\ge \pi(R)/2\). Counting the marks
in the cluster of \(x_i\) on this event gives
\[
 \begin{aligned}
 \sum_{j=1}^m \PP_{B(s)}(\mathcal A_i,\ x_i\conn x_j)
 &=\EE[\ind_{\mathcal A_i}N_i]\\
 &\ge \theta m\pi(R)\,\PP(\mathcal A_i,N_i\ge\theta m\pi(R))
 \ge m\pi(R)^2/112 .
 \end{aligned}
\]

To ensure \(|x_i-x_j|\asymp R\), we discard nearby indices.
Keeping \(\mathcal A_i\) in the sum lets us use \eqref{tree} with
\(T=\partial B(s)\), giving
\[
 \PP_{B(s)}(\mathcal A_i,\ x_i\conn x_j)
 \le \big(\PP(\mathcal A_i)+\PP(\mathcal A_j)\big)\pi(|x_i-x_j|/3)
 \le C\pi(R)\pi(|i-j|/3).
\]
Fix \(h=\lfloor\beta R\rfloor\) with \(\beta>0\) sufficiently small.
By \eqref{levels}, \eqref{record-small} and \(m\asymp R\), for large \(R\),
\[
 \sum_{|i-j|\le h}\PP_{B(s)}(\mathcal A_i,\ x_i\conn x_j)
 \le C\pi(R)S(h+1)
 \le C\beta^{1-a}R\pi(R)^2
 \le \frac{m\pi(R)^2}{224}.
\]
Since \(B(s)-x_j\subseteq B(R)\),
\begin{equation}\label{seed}
 \max_{|i-j|>h}\tau_R(x_i-x_j)
 \ge \frac1m\sum_{|i-j|>h}\PP_{B(s)}(\mathcal A_i,\ x_i\conn x_j)
 \ge \Big(\frac1{112}-\frac1{224}\Big)\pi(R)^2
 =\frac{\pi(R)^2}{224}.
\end{equation}
For a maximizing \(j\), put \(v_0=x_i-x_j\). Then
\(\beta R\le |v_0|\le 2m\le R/2\).

Starting from \(v_0\), we move one endpoint along a shorter path.
Apply Lemma~\ref{local-marks} again with
\(s'=\lfloor\beta R/300\rfloor\). Write \(Q'\subseteq B(m')\)
for the new path and \(w_1,\ldots,w_{m'}\) for its marks, with
\((w_i)_1=i\). In fresh bonds on \(B(s')\), set
\[
 \mathcal A_i'=\{w_i\conn\partial B(s')\},\qquad
 N_i'=\#\{1\le j\le m':w_i\conn w_j\}.
\]
Each of the six moves \(g(w_i-w_j)\), with \(g\) a signed
permutation, has length at most \(2m'\). Since \(m'\le s'/10\),
every intermediate displacement \(v\) satisfies
\[
 4s'\le \beta R/2\le |v_0|-12m'\le |v|
 \le |v_0|+12m'\le R .
\]

We will use the same starting index \(i\) for two moves. We
therefore select the possible starts before choosing \(v\) or \(g\).
Fix \(0<\kappa\le1\) and put
\[
 \theta=\frac{\kappa \pi(R)}{56\pi(s')},\qquad
 B_i=\mathcal A_i'\cap\{N_i'<\theta m'\pi(R)\}.
\]
The possible starting indices form the set
\[
 I_\kappa=\{1\le i\le m':\PP(B_i)\le28\theta\pi(R)\}.
\]
By \eqref{bad} applied to \(Q'\), we have \(|I_\kappa|\ge 3m'/4\).
For each \(i\in I_\kappa\), we claim that for every signed permutation
\(g\), every \(L\ge2s'\) and every \(v\) with \(|v|\ge4s'\)
and \(\tau_L(v)\ge\kappa \pi(R)^2\),
\begin{equation}\label{move-sum}
 \sum_{j=1}^{m'} \pi(|i-j|/3)
       \sqrt{\tau_{L+2m'}\big(v+g(w_i-w_j)\big)}
 \ge c\kappa^2\left(\frac{\pi(R)}{\pi(s')}\right)^2m'\pi(R)^2 .
\end{equation}

To prove this, put
\[
 y=w_i+g^{-1}v,\qquad U=w_i+B(L),\qquad
 E=\{w_i\conn y\text{ in }U\}.
\]
The map \(x\mapsto g(x-w_i)\) sends \(U\) to \(B(L)\) and
\((w_i,y)\) to \((0,v)\), so \(\PP(E)=\tau_L(v)\).
Since \(B(s')\subseteq U\), on \(E\) every mark \(w_j\)
connected to \(w_i\) in \(B(s')\) also reaches \(y\) in \(U\).
Moving the start to \(w_j\) gives
\[
 v'=g(y-w_j)=g(y-w_i)+g(w_i-w_j)=v+g(w_i-w_j).
\]

On \(E\), both \(\mathcal A_i'\) and an arm from \(y\) to \(y+\partial B(s')\)
occur. Since \(|y|\ge4s'-m'>2s'\), this arm is independent of \(B_i\)
(Figure~\ref{fig:move}). This supplies the second factor of order \(\pi(R)\),
\[
 \begin{aligned}
 \PP(E\cap B_i)
 &\le \PP(B_i,\ y\conn y+\partial B(s'))\\
 &= \PP(B_i)\pi(s')\le 28\theta \pi(R)\pi(s')=\kappa \pi(R)^2/2,\\
 \PP(E\setminus B_i)&\ge\tau_L(v)-\kappa \pi(R)^2/2\ge\kappa \pi(R)^2/2 .
 \end{aligned}
\]

\begin{figure}[ht]
\centering
\begin{tikzpicture}[x=1cm,y=1cm,>=stealth,
 box/.style={draw=black!60,fill=black!4,line width=.65pt}]
 \draw[box] (-1.55,-1.36) rectangle (1.17,1.36);
 \draw[box] (6.04,-1.36) rectangle (8.76,1.36);
 \node[above] at (-.19,1.38) {\(B(s')\)};
 \node[above] at (7.4,1.38) {\(y+B(s')\)};
 \coordinate (i) at (-.41,.38);
 \coordinate (j) at (.30,-.48);
 \coordinate (y) at (7.4,0);
 \draw[thick,black!60] (-.96,-.74)--(-.64,-.74)--(-.64,.38)--(i)
 --(.03,.38)--(.03,-.48)--(j)--(.52,-.48)--(.52,.54)--(.8,.54);
 \draw[->,very thick,black] (i)--node[above,pos=.52] {\(g^{-1}v\)} (y);
 \draw[->,very thick,black!65] (j)--node[below,pos=.51] {\(g^{-1}v+w_i-w_j\)} (y);
 \fill (i) circle (2.1pt) node[above] {\(w_i\)};
 \fill (j) circle (2.1pt) node[below] {\(w_j\)};
 \fill (y) circle (2.1pt) node[above right] {\(y\)};
 \node[below,font=\small] at (-.19,-1.4) {local count};
 \node[below,font=\small] at (7.4,-1.4) {independent arm};
\end{tikzpicture}
\caption{Moving the start from \(w_i\) to \(w_j\) with \(y\) fixed.}
\label{fig:move}
\end{figure}
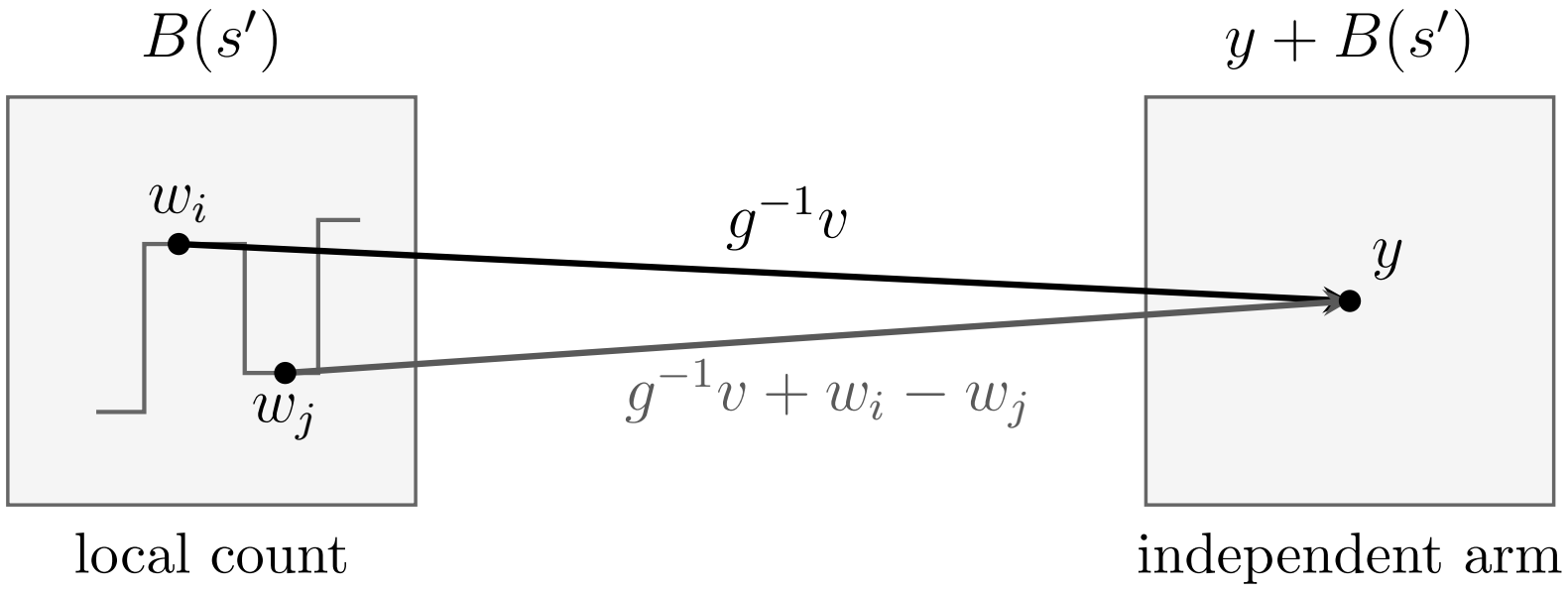

Counting the \(N_i'\ge\theta m'\pi(R)\) possible starts on \(E\setminus B_i\) gives
\begin{equation}\label{partners}
 \begin{aligned}
 \sum_{j=1}^{m'}\PP_U(w_i\conn y,\ w_i\conn w_j)
 &\ge \EE[\ind_E N_i']\\
 &\ge\theta m'\pi(R)\,\PP(E\setminus B_i)
 \ge \tfrac12\theta\kappa m'\pi(R)^3 .
 \end{aligned}
\end{equation}
The three pairwise probabilities satisfy
\[
 \begin{aligned}
 \tau_U(w_i,y)&=\tau_L(v)\le\pi(s')^2,\\
 \tau_U(w_i,w_j)&\le \pi(|w_i-w_j|/3)^2\le \pi(|i-j|/3)^2,\\
 \tau_U(w_j,y)&=\PP_{g(U-w_j)}(0\conn v')\le\tau_{L+2m'}(v').
 \end{aligned}
\]
The first two bounds use disjoint endpoint boxes.
For the third, \(x\mapsto g(x-w_j)\) sends \(y\) to \(v'\) and
\(U\) to \(g(w_i-w_j)+B(L)\subseteq B(L+2m')\).
By \eqref{three},
\[
 \PP_U(w_i\conn y,\ w_i\conn w_j)
 \le \sqrt8\,\pi(s')\pi(|i-j|/3)\sqrt{\tau_{L+2m'}(v')}.
\]
For \(j=i\) use \(\sqrt{\tau_L(v)}\le\pi(s')\) and \(\pi(0)=1\).
Summing over \(j\), comparing with \eqref{partners} and substituting
\(\theta=\kappa\pi(R)/(56\pi(s'))\) gives \eqref{move-sum}.

Since \(s',m'\asymp R\), \eqref{record-small}--\eqref{record}
give \(\pi(R)\le\pi(s')\le C\pi(R)\) and \(S(m')\le Cm'\pi(R)\).
The sum in \eqref{move-sum} is therefore at least \(c_\kappa m'\pi(R)^2\).
Fix \(0<t\le1\) with \(6Ct\le c_\kappa/2\).
By \eqref{levels}, the terms with \(\sqrt{\tau_{L+2m'}(v')}<t\pi(R)\)
contribute at most
\[
 t\pi(R)\sum_{j=1}^{m'}\pi(|i-j|/3)
 \le 6t\pi(R) S(m')\le 6Ctm'\pi(R)^2\le \tfrac12 c_\kappa m'\pi(R)^2.
\]
Each remaining square root is at most \(\pi(s')\), since
\(|v'|\ge4s'-2m'\ge3s'\). If \(k\) indices remain, \eqref{levels}
and \eqref{record-small} give
\[
 c_\kappa m'\pi(R)^2/2\le 6\pi(s')S(k)
 \le C R\pi(R)^2(k/R)^{1-a}.
\]
Since \(m'\asymp R\) and \(a<1\), we have \(k\ge c'_\kappa m'\).
The threshold \(t=t(\kappa)>0\) can be fixed before choosing
\(i,v,L\) or \(g\). For every \(i\in I_\kappa\), we have thus found
at least \(c'_\kappa m'\) partners \(j\) such that
\[
 \tau_{L+2m'}\big(v+g(w_i-w_j)\big)\ge t(\kappa)^2\pi(R)^2 .
\]
The partners may depend on \(v,L\) and \(g\), but the set of
starting indices \(I_\kappa\) does not.

Many pairs can give the same displacement. For example, if
\(w_i=ie_1\) for all \(i\), then \(w_i-w_j\) depends only on \(i-j\).
We use two moves in each coordinate direction, with the same
starting mark \(w_i\) in both moves. For \(k=1,2,3\), take
\(g_k\) in the first move and \(-\mathcal R_k g_k\) in the second.
With partners \(j,\ell\), the successive displacements are
\[
 v'=v+g_k(w_i-w_j),\qquad
 v''=v'-\mathcal R_k g_k(w_i-w_\ell).
\]
Recall that \(g_k\) swaps coordinates \(1\) and \(k\), and
\(\mathcal R_k\) changes only the sign of coordinate \(k\).
Thus the two copies of \(g_kw_i\) cancel in every coordinate
except \(k\), where they add up to \(2(w_i)_1=2i\). Hence
\[
 \begin{aligned}
 v''-v
 &= (g_kw_i-\mathcal R_k g_kw_i)-g_kw_j+\mathcal R_k g_kw_\ell= 2i e_k-g_kw_j+\mathcal R_k g_kw_\ell .
 \end{aligned}
\]
Once \(j,\ell\) are fixed, changing \(i\) affects only coordinate \(k\).

We check that both moves can use the same \(i\). Suppose
\(\tau_L(v)\ge\kappa\pi(R)^2\), starting with
\(v=v_0\), \(L=R\) and \(\kappa=1/224\) by \eqref{seed}.
The first move will give the threshold \(\kappa'=t(\kappa)^2\).
We therefore know both sets \(I_\kappa\) and \(I_{\kappa'}\)
before choosing \(j\), even though \(v'\) depends on \(j\).
By \eqref{bad},
\[
 |I_\kappa\cap I_{\kappa'}|
 \ge |I_\kappa|+|I_{\kappa'}|-m'
 \ge \tfrac34 m'+\tfrac34 m'-m'=\tfrac12 m'.
\]
Fix \(i\) in this intersection. Since \(i\in I_\kappa\), at least
\(c'_\kappa m'\) choices of \(j\) give
\(\tau_{L+2m'}(v')\ge\kappa'\pi(R)^2\).
For each such \(j\), we still have \(|v'|\ge4s'\). Since
\(i\in I_{\kappa'}\), we can apply the same bound at \(v'\)
with radius \(L+2m'\) and the second signed permutation.
At least \(c'_{\kappa'}m'\) choices of \(\ell\) then give
\[
 \tau_{L+4m'}(v'')\ge t(\kappa')^2\pi(R)^2 .
\]
The choices of \(\ell\) may vary with \(j\). Counting them
separately for each \((i,j)\) gives at least
\[
 \underbrace{(m'/2)}_{\text{choices of }i}
 \ \underbrace{(c'_\kappa m')}_{j\text{ for each }i}
 \ \underbrace{(c'_{\kappa'}m')}_{\ell\text{ for each }(i,j)}
 \ \ge\ c(m')^3
\]
ordered triples for this direction.

Repeat for \(k=1,2,3\), each time starting from the displacement
just obtained. Every earlier choice leaves at least \(c(m')^3\)
triples for the next direction. The threshold is updated only
six times, so its final value is bounded below by a positive
constant depending only on \(a\). We obtain at least \(c(m')^9\)
lists
\[
 (i_1,j_1,\ell_1),\quad(i_2,j_2,\ell_2),\quad(i_3,j_3,\ell_3).
\]
Every list gives a final vector \(v\in B(R)\) with
\(\tau_{8R}(v)\ge\tau_{R+12m'}(v)\ge c\pi(R)^2\).

It remains to count how many lists can give the same \(v\).
Fix \(v\) and the six partner indices \(j_k,\ell_k\), \(1\le k\le3\).
Adding the three increments gives
\[
 2(i_1,i_2,i_3)
 =v-v_0+\sum_{k=1}^3
       \big(g_kw_{j_k}-\mathcal R_k g_kw_{\ell_k}\big).
\]
The right side is now fixed. Its \(k\)-th coordinate determines
\(i_k\) by division by two, so at most one triple of starting
indices is possible. Each of the six partner indices has at most
\(m'\) choices. Thus each \(v\) occurs at most \((m')^6\) times,
and \(m'\asymp R\) gives
\[
 \#\{v\in B(R):\tau_{8R}(v)\ge c\pi(R)^2\}
 \ge \frac{c'(m')^9}{(m')^6}\ge c''R^3 .
 \qedhere
\]
\end{proof}

\section{From good displacements to a prescribed pair}\label{sec:general}

\subsection{Translating a displacement}\label{sec:shifts}

Fix \(0<a<1\). Throughout this subsection \(n\) is a sufficiently
large \(a\)-record. Constants may depend on \(a\). Put
\[
 G_j=B((8+j)n),\qquad F_j(z)=\frac{\tau_{G_j}(0,z)}{\pi(n)^2}
 \quad(j\ge0).
\]
By Proposition~\ref{density}, for some \(c_*>0\),
\[
 H=\{y\in B(n):F_0(y)\ge c_*\},\qquad |H|\ge c_*n^3 .
\]
We will show that for each \(h\in B(4n)\), a positive fraction
of the \(y\)'s in \(H\) satisfy \(F_{25}(y+h)\ge c\).

\begin{lemma}\label{lem:mark}
There is a random path in \(B(n)\) from \(0\) to the face
\(\{x\in B(n):x_1=n\}\) with marks \(w_0,\ldots,w_n\)
satisfying \((w_t)_1=t\). Given the path, choose \(W\) uniformly
among its marks. For every \(j\ge1\), \(z\in\ZZ^3\) and signed
permutation \(g\),
\begin{equation}\label{step}
              \EE F_{j-1}(z-gW)\le C F_j(z).
\end{equation}
\end{lemma}
\begin{proof}
In \(G_j\) use the exploration of Lemma~\ref{attach} from \(0\)
to \(\partial B(n)\). On \(A_n\), stop its projection at the
first visit to \(\partial B(n)\). The law of this initial segment
is the same for all \(j\). Indeed, use the same chains and
attachment points for the vertices in \(B(n)\). Until the
first boundary chain is visited, a neighbor is an admissible
continuation precisely when the corresponding bond is open and
the neighbor can reach a boundary chain in the inner graph
with the past deleted. Any continuation to a terminal leaf
must first reach such a chain. Conversely the first boundary
chain reached is untouched by the past and leads by sure bonds
to its terminal leaf. Thus the choices up to this visit can be
coupled identically in all the boxes.

Some face contains the first point hit on \(\partial B(n)\)
with probability at least \(\pi(n)/6\). By relabeling
the graph we may take this face to be \(x_1=n\). Denote this
event by \(E\), so \(E\subseteq A_n\). Under the law given \(E\),
let \(w_t\) be the first visit of the projected path to the level
\(x_1=t\) and put \(W=w_T\), with \(T\) uniform on \(\{0,\ldots,n\}\)
and independent of the path.

Fix a full exploration \(\Gamma=\gamma\) for which \(E\) holds.
Since \(w_t+G_{j-1}\subseteq G_j\), \eqref{hit} gives, for \(z\in G_j\),
\[
 p_\gamma(z)\ge\frac1{12S(n)}\sum_{t=0}^n\tau_{G_j}(z,w_t)
 \ge\frac{\pi(n)^2}{12S(n)}\sum_{t=0}^n F_{j-1}(z-w_t).
\]
By \eqref{uniform} the conditional probability of \(0\conn z\)
given \(\Gamma=\gamma\) is at least \(p_\gamma(z)/3\).
Restricting to \(E\) and averaging gives
\[
 F_j(z)\ge\frac{(n+1)\PP(E)}{36S(n)}\EE F_{j-1}(z-W)
          \ge c\,\EE F_{j-1}(z-W),
\]
where we used \eqref{record}. For \(z\notin G_j\) both sides
vanish. Replacing \(z\) by \(g^{-1}z\) and using the symmetry
of the \(F_i\)'s gives \eqref{step}.
\end{proof}

\begin{lemma}\label{product}
For \(m=25\) and every \(h\in B(4n)\),
\begin{equation}\label{pairaverage}
       \sum_{y\in H} F_0(y)F_m(y+h)\ge c n^3 .
\end{equation}
\end{lemma}
\begin{proof}
We decompose \(h\) into random steps \(W_1,\ldots,W_m\) such that
\begin{equation}\label{step-marginal}
 \sum_{j=1}^m W_j=h,\qquad |W_j|\le n,\qquad
 \EE F_{j-1}(z-W_j)\le C F_j(z).
\end{equation}
Only the marginal law of each step enters the last inequality.

Fix a coordinate \(k\), let \(t=\lfloor |h_k|/4\rfloor\le n\)
and sample the path and the level \(T\) of Lemma~\ref{lem:mark}.
For \(s\in\{T,t-T\}\) put
\[
 V_s=\operatorname{sgn}(h_k)\operatorname{sgn}(s)\,g_k w_{|s|},
 \qquad (V_s)_k=\operatorname{sgn}(h_k)s,
\]
where we set \(\operatorname{sgn}(0)=1\). Use two copies of the four steps
\[
 V_T,\quad -\mathcal R_k V_T,\quad V_{t-T},\quad
 -\mathcal R_k V_{t-T}.
\]
Their sum over the two copies is \(4\operatorname{sgn}(h_k)t e_k\).
Conditionally on the path, each of \(T,t-T\) is uniform on
\(n+1\) consecutive integers in \([-n,n]\). Hence for either
choice of \(s\) and every \(f\ge0\),
\[
 \EE f(V_s)\le\EE f(g_kW)+\EE f(-g_kW).
\]
The same argument applies after composing \(f\) with
\(-\mathcal R_k\). Thus \eqref{step} gives the last inequality
of \eqref{step-marginal} for all eight steps.

Doing this for \(k=1,2,3\) leaves a vector \(W_m\) of norm at
most three. If \(z-W_m\in G_{m-1}\), we may join it to \(z\)
by a fixed path of at most nine bonds in \(G_m\), since \(n\ge3\).
Harris-FKG inequality gives \(F_m(z)\ge p_c^9 F_{m-1}(z-W_m)\).
This proves \eqref{step-marginal}.

Choose \(Y_0\) uniformly in \(H\), independently of all the steps,
and put
\[
 Y_j=Y_0+\sum_{i=1}^j W_i,\qquad X_j=F_j(Y_j).
\]
Then \(Y_j\in G_j\), so \(X_j>0\). We cannot apply
\eqref{step-marginal} directly at \(z=Y_j\), since \(Y_j\)
depends on \(W_j\). Instead, given all the steps, \(Y_j\)
is uniform on a translate of \(H\) in \(G_j\). Consequently,
\[
 \EE\left[\frac{X_{j-1}}{X_j}\,\middle|\,W_1,\ldots,W_m\right]
 \le\frac1{|H|}\sum_{z\in G_j}\frac{F_{j-1}(z-W_j)}{F_j(z)} .
\]
By \eqref{step-marginal} at each fixed \(z\), we obtain
\(\EE[X_{j-1}/X_j]\le C|G_j|/|H|\le C'\).
Thus with probability at least \(1/2\) all \(m\) ratios are at most
\(2mC'\). On this event
\(F_m(Y_0+h)=X_m\ge(2mC')^{-m}X_0\ge c\).
Since \(X_0\ge c_*\), this proves \eqref{pairaverage}.
\end{proof}

\subsection{The two-point function at a record}

\begin{lemma}\label{lem:local}
For each \(0<a<1\) and every \(a\)-record \(n\),
\begin{equation}\label{local}
              \inf_{|x|\le2n}\tau_{36n}(x)\ge c_a\pi(n)^2 .
\end{equation}
\end{lemma}
\begin{proof}
We may take \(n\) sufficiently large. Fix \(x\in B(2n)\) and put
\[
 J(x)=\sum_{u\in B(2n)}\PP_{B(36n)}(0\conn u,\,u\conn x).
\]
By \eqref{three}, which holds trivially also for coincident
vertices, and Cauchy--Schwarz,
\begin{equation}\label{joint-upper}
 \begin{aligned}
 J(x)&\le\sqrt{8\,\tau_{36n}(x)}
                 \sum_{u\in B(2n)}\sqrt{\tau(u)\tau(u-x)}\\
     &\le\sqrt{8\,\tau_{36n}(x)}\,\chi(4n)
      \le C_a n^3\pi(n)^2\sqrt{\tau_{36n}(x)} .
 \end{aligned}
\end{equation}
In the last step we used \eqref{sums} and \eqref{record}.

For the lower bound take \(m=25\) and use the notation of
Section~\ref{sec:shifts}. Translate \(u\) to the origin. Since
\(u+G_{m+1}\subseteq B(36n)\), we can use the same
exploration from \(0\) to \(\partial B(n)\) in \(G_{m+1}\) for
each summand. Only the two points \(-u,x-u\) change.
On the event \(E\) in the proof of Lemma~\ref{lem:mark}, choose
\(w,w'\) independently and uniformly among the marks given
\(\Gamma\). As \(w_t+G_j\subseteq G_{m+1}\) for \(j\in\{0,m\}\),
the same application of \eqref{hit} gives
\[
 \begin{aligned}
 p_\Gamma(-u)&\ge c_a\pi(n)\,\EE[F_0(u+w)\mid\Gamma],\mbox{ and }
 p_\Gamma(x-u)\ge c_a\pi(n)\,\EE[F_m(u+w'-x)\mid\Gamma].
 \end{aligned}
\]
The two hitting events may share bonds. Applying \eqref{both}
and using the conditional independence of the two \emph{marks}
and \(\PP(E)\ge\pi(n)/6\), we obtain
\begin{equation}\label{joint}
 J(x)\ge c_a\pi(n)^3
 \EE\left[\sum_{u\in B(2n)} F_0(u+w)F_m(u+w'-x)\,\middle|\,E\right].
\end{equation}
For fixed \(w,w'\), set \(h=w'-w-x\in B(4n)\). Every \(y\in H\)
occurs as \(u+w\), since \(u=y-w\in B(2n)\). Thus the sum
is at least \(\sum_{y\in H}F_0(y)F_m(y+h)\ge c_a n^3\) by
Lemma~\ref{product}. Comparing with \eqref{joint-upper} proves
\eqref{local}. Bounded values of \(n\) are covered by decreasing
\(c_a\).
\end{proof}

\subsection{From records to arbitrary radii}\label{sec:records-all}

\begin{lemma}\label{lem:cross}
For \(1\le t\le R\) we have \(\pi(R)\le\pi(t)W(t,R)\).
If \(t\) is an \(a\)-record, then
\begin{equation}\label{eq:record-qm}
                 W(t,R)\le C_a\,\frac{\pi(R)}{\pi(t)}
                 \qquad(R\ge2t).
\end{equation}
\end{lemma}
\begin{proof}
The first assertion follows from BK as in the introduction.
For the second, join a new source \(o\) to all vertices of
\(\partial B(R)\) by sure bonds in a box containing \(B(R)\)
and \(B(36t)\). By stopping paths at the boundary,
\[
             \PP(o\conn0\mid o\conn B(t))=\frac{\pi(R)}{W(t,R)} .
\]
Every simple path from \(o\) to \(B(t)\) visits the layers
\(\partial B(t+i)\), \(0\le i\le t\). Mark its first visit \(w_i\)
to each such layer. In fresh bonds the probability of hitting
the path from \(0\) is at least
\[
 \frac1{12S(t)}\sum_{i=0}^t\tau_{36t}(w_i)
 \ge c_a\,\frac{(t+1)\pi(t)^2}{S(t)}\ge c'_a\pi(t)
\]
by \eqref{hit}, \eqref{local} and \eqref{record}. Now apply
\eqref{uniform} with target \(B(t)\) and test set \(\{0\}\).
\end{proof}

\begin{proof}[Proof of Theorem~\ref{thm:qm}]
Take \(\xi=1/2\) in Theorem~\ref{thm:annulus} and fix
\(\max\{1/2,1-\delta_0\}<a<1\). Suppose that \(t\) is an
\(a\)-record and there is no further record in \((t,Nt]\).
Then \((kt)^a\pi(kt)\le t^a\pi(t)\) for \(1\le k\le N\).
By \eqref{eq:record-qm}, taking \(C_a\ge1\) to include \(k=1\),
\[
 W(t,kt)\le C_a k^{-a}\qquad(1\le k\le N).
\]
Since \(a>1/2\), the hypothesis of Theorem~\ref{thm:annulus}
holds with \(K=C_a\). Thus, for \(N\ge N_0(C_a,1/2)\),
\begin{equation}\label{eq:ann-input}
              N^{-1+\delta_0}\le W(t,Nt)\le C_a N^{-a}.
\end{equation}
As \(a>1-\delta_0\), this bounds \(N\) independently of \(t\).
Hence there is an integer \(D\) such that every \(a\)-record
\(t\) is followed by another in \((t,Dt]\). Since \(1\) is a
record, every interval \([R,DR]\) contains a record.

Taking such a record \(s\) gives, for \(1\le r\le R\),
\begin{equation}\label{eq:record-ratio}
      \pi(r)\le(s/r)^a\pi(s)\le D^a(R/r)^a\pi(R).
\end{equation}
Summing over \(r\) gives \(S(R)\le CR\pi(R)\), since \(a<1\).
Hence Lemma~\ref{gap} gives, for some \(0<\kappa\le a\),
\[
 \pi(R)\le\av(R)\le C(r/R)^\kappa\av(r)
                 \le C'(r/R)^\kappa\pi(r).
\]
Now take a record \(t\in[r,Dr]\). For \(R\ge2t\),
\[
 W(r,R)\le W(t,R)\le C_a\,\frac{\pi(R)}{\pi(t)}
                    \le C\,\frac{\pi(R)}{\pi(r)} .
\]
For \(R<2t\), use \(W(r,R)\le1\) and \eqref{eq:record-ratio}.
Together with Lemma~\ref{lem:cross} this proves \eqref{eq:qm}.
The relation \eqref{eq:qm-three} follows by cancellation, with
\(W(0,R)=\pi(R)\).

Finally choose a record \(t\in[n,Dn]\). By \eqref{local} and
\eqref{eq:record-ratio}, with \(K_0=36D\),
\begin{equation}\label{eq:sharp-local}
 \inf_{|x|\le2n}\tau_{K_0n}(x)\ge c_a\pi(t)^2\ge c\pi(n)^2 .
\end{equation}
For \(|x|\ge n\) the disjoint endpoint arms give
\(\tau(x)\le\pi(n/3)^2\le C\pi(n)^2\).
Sum \eqref{eq:sharp-local} over \(B(n)\) for the lower bound
on \(\chi(n)\) and use \eqref{sums} for the upper bound.
\end{proof}

\section{Cluster volume and critical exponents}\label{sec:volume}

Recall that \(M(n)=n^3\pi(n)\) and \(U_n\le V_n=|\mathcal C_0\cap B(n)|\).
We use \eqref{eq:qm} in both directions. The lower bound on
\(\pi(R)/\pi(r)\) controls the contribution of nearby vertices
to the moments of \(V_n\). The upper bound determines how many
disjoint pieces of an arm we can test for the lower tail of \(U_n\).

\begin{proof}[Proof of Theorem~\ref{thm:volume}]
\emph{Upper tail.}
Fix an integer \(k\ge1\). For \(x_0=0\) and \(x_1,\ldots,x_k\in B(n)\), put
\[
 d_i=\min_{0\le j\le k,\,j\ne i}|x_i-x_j|\quad(0\le i\le k),
 \qquad
 \ell_i=\min_{0\le j<i}|x_i-x_j|\quad(1\le i\le k).
\]
If all these vertices lie in one cluster, each \(x_i\) has an
arm to distance \(d_i/3\). The boxes \(x_i+B(d_i/3)\) are disjoint
for distinct locations, and repeated vertices require no bonds.
Thus by independence and \eqref{eq:qm},
\begin{equation}\label{vol:arms}
 \PP(x_1,\ldots,x_k\in\mathcal C_0)
 \le\prod_{i=0}^k\pi(d_i/3)
 \le (C\pi(n))^{k+1}\prod_{i=0}^k
             \left(\frac{n}{1+d_i}\right)^a .
\end{equation}
Here \(d_i\le2n\), and for \(d_i<3\) we used \(\pi(n)\ge cn^{-a}\).

We wish to sum over \(x_k,x_{k-1},\ldots,x_1\) in this order.
To replace \(d_i\) by \(\ell_i\), observe that for every \(t\ge0\),
\[
 \#\{0\le i\le k:d_i\le t\}
 \le 2\#\{1\le i\le k:\ell_i\le2t\}.
\]
Indeed, consider the indices on the left which are not counted
on the right. The corresponding vertices are at mutual distances
greater than \(2t\), and each has a later vertex within distance
\(t\). These later vertices are distinct and their indices are
counted on the right.

Set \(r=nk^{-1/3}\). By the preceding inequality, the \(j\)-th smallest \(d_i\) is at least half
the \(\lceil j/2\rceil\)-th smallest \(\ell_i\). Hence
\[
 \prod_{i=0}^k\left(1\vee\frac{r}{1+d_i}\right)^a
 \le \prod_{i=1}^k\left(1\vee\frac{2r}{1+\ell_i}\right)^{2a}.
\]
For fixed \(x_0,\ldots,x_{i-1}\) and \(r\ge1\), we have
\[
 \sum_{x_i\in B(n)}\left(1\vee\frac{2r}{1+\ell_i}\right)^{2a}
 \le |B(n)|+i\sum_{v\in B(2r)}
                 \left(\frac{2r}{1+|v|}\right)^{2a}
 \le Cn^3 .
\]
Indeed, \(2a<3\), so the sum over \(v\) is at most \(Cr^3\)
and \(kr^3=n^3\). For \(r<1\) the summand on the left is at
most \(2^{2a}\), so the same bound holds.

Since \(n/r=k^{1/3}\), expanding \(V_n^k\) and summing
\eqref{vol:arms} in reverse order gives
\[
 \EE V_n^k\le (C\pi(n))^{k+1}k^{a(k+1)/3}(Cn^3)^k
 \le \pi(n)\big(C' k^{a/3}M(n)\big)^k .
\]
By Markov's inequality,
\[
 \PP(V_n>\lambda M(n)\mid A_n)
 \le \frac{\EE V_n^k}{\pi(n)(\lambda M(n))^k}
 \le (C' k^{a/3}/\lambda)^k.
\]
Taking \(k=\lfloor c_1\lambda^{3/a}\rfloor\) with
\(C'c_1^{a/3}\le1/2\) gives the upper tail for large \(\lambda\).

\medskip
\noindent\emph{Lower tail.}
Fix an integer \(b>K_0+3\). We first show that for integers \(1\le r\le n/(2b)\),
\begin{equation}\label{vol:laplace}
 \EE[e^{-U_n/M(r)}\mid A_n]\le e^{-c_0 n/r}.
\end{equation}
In \(B(n)\) attach a leaf to each vertex and open the leaf bonds
independently with probability \(1-e^{-1/M(r)}\). Write
\(\mathcal L\) for the set of leaves. Given the lattice bonds,
\(0\) misses \(\mathcal L\) with probability \(e^{-U_n/M(r)}\).
By \eqref{uniform} it suffices to bound the probability that a
fixed path from \(0\) to \(\partial B(n)\) misses \(\mathcal L\)
in fresh bonds.

For one piece of the path, let \(T\) be any path from \(0\) to
\(\partial B(r)\) in \(B(r)\). Sample all bonds afresh, including
those of \(T\). Put
\[
 X=\sum_{z\in B(r)}\ind_{\{z\conn T\text{ in }B(br)\}},\qquad
 p_z=\PP_{B(br)}(z\conn T),\qquad \mu=\EE X .
\]
Mark the first visit \(w_i\) of \(T\) to each radius \(0\le i\le r\).
For \(z\in B(r)\), we have \(|w_i-z|\le2r\) and
\(z+B(K_0r)\subseteq B(br)\). Hence \eqref{hit},
\eqref{eq:sharp-local} and \(S(r)\le Cr\pi(r)\) give
\[
 p_z\ge\frac1{12S(r)}\sum_{i=0}^r\tau_{K_0r}(w_i-z)
 \ge c\pi(r),\qquad \mu\ge cM(r).
\]
For \(z,w\in B(r)\), use BK if their clusters in \(B(br)\) are
distinct and \eqref{tree} if they coincide. This gives
\[
 \PP_{B(br)}(z\conn T,\ w\conn T)
 \le p_zp_w+(p_z+p_w)\pi(|z-w|/3).
\]
Summing and using \eqref{sums},
\[
 \EE X^2\le\mu^2+C\mu r^2S(r)\le C'\mu^2 .
\]
Thus \(\PP(X\ge\mu/2)\ge c\). Given the lattice bonds on this event,
at least one of these \(X\) vertices has an open leaf bond with
probability \(1-e^{-X/M(r)}\ge c'\). This proves a uniform lower
bound on the probability of reaching a leaf from \(T\) inside
\(B(br)\).

Now fix a simple path \(\gamma\) from \(0\) to \(\partial B(n)\)
in \(B(n)\). Let \(z_j\) be its first visit to radius \(3brj\),
\(0\le j\le\lfloor n/(6br)\rfloor\). From \(z_j\) follow
\(\gamma\) until it first reaches \(z_j+\partial B(r)\).
The preceding estimate applies to each such piece by translation.
Since \(|z_j|\le n/2\) and \(|z_i-z_j|\ge3br|i-j|\), the boxes
\(z_j+B(br)\) are disjoint and contained in \(B(n)\). The tests
are therefore independent in fresh bonds. Applying \eqref{uniform}
with source \(0\), target \(\partial B(n)\) and test set \(\mathcal L\),
we obtain
\[
 \EE[e^{-U_n/M(r)}\mid A_n]
 \le\left(\sup_\gamma\PP(\gamma\nconn\mathcal L)\right)^{1/3}
 \le (1-c)^{(1+\lfloor n/(6br)\rfloor)/3},
\]
which proves \eqref{vol:laplace}.

Put \(s=\lambda^{1/(2-\kappa)}\). Since \(U_n\ge n+1\) on \(A_n\)
and \(M(n)\le Cn^{3-\kappa}\) by \eqref{eq:qm}, the lower-tail
event is empty for \(s>C_1n\). For \(4bD\le s\le C_1n\), take
\(r=\lceil Dn/s\rceil\), where \(D\ge C_1\) is a large constant.
Then \(s/(2D)\le n/r\le s/D\), and by \eqref{eq:qm},
\[
 \frac{M(n)}{\lambda M(r)}
 \le \frac{C}{\lambda}\left(\frac nr\right)^{3-\kappa}
 \le C D^{-(2-\kappa)}\frac nr\le\frac{c_0n}{2r}
\]
on choosing \(D\) large enough. By \eqref{vol:laplace},
\[
 \PP(U_n<M(n)/\lambda\mid A_n)
 \le \exp\left(\frac{M(n)}{\lambda M(r)}-\frac{c_0n}{r}\right)
 \le e^{-cs}.
\]
Increasing \(C\) to cover bounded \(\lambda\) proves
\eqref{eq:sharp-conditional}.

\medskip
\noindent\emph{Moments and total volume.}
Integrating the two tails gives bounded positive moments of all
orders for \(V_n/M(n)\) and \(M(n)/U_n\) given \(A_n\).
Fix \(\lambda\) so large that, with conditional probability at
least \(1/2\), both \(U_n\) and \(V_n\) lie between \(M(n)/\lambda\)
and \(\lambda M(n)\). This gives the reverse bounds in
\eqref{eq:sharp-moments}.

Let \(F(t)\) denote either \(\PP(|\mathcal C_0|\ge t)\) or
\(\EE[1-e^{-|\mathcal C_0|/t}]\). On \(A_n^c\) the whole cluster
lies in \(B(n)\). Hence for fixed \(u>0\), by \eqref{eq:sharp-pair},
\[
 F(uM(n))\le \pi(n)+\frac{\chi(n)}{uM(n)}\le C_u\pi(n).
\]
For the lower bound put \(R=Ln\) with \(L\) a positive integer. Since \(M(R)/M(n)\ge cL^{3-a}\)
by \eqref{eq:qm}, we may fix \(L\) so large that \(M(R)\ge u\lambda M(n)\).
It follows that
\[
 F(uM(n))\ge(1-e^{-1})\pi(R)\,\PP(U_R\ge M(R)/\lambda\mid A_R)
 \ge c_u\pi(n).
\]
This proves \eqref{eq:sharp-volume}.
\end{proof}

\medskip
\noindent\hypertarget{critical-exponents}{\textbf{Critical exponents.}}
Put
\[
 r_n=-\frac{\log\pi(n)}{\log n}\quad(n\ge2),\qquad
 \rho_-=\liminf_{n\to\infty}r_n,\qquad
 \rho_+=\limsup_{n\to\infty}r_n .
\]
By \eqref{eq:qm}, \(0<\kappa\le\rho_-\le\rho_+\le a<1\).
For any sequence \(|x_n|=n\), \eqref{eq:sharp-pair} gives
\[
 -\frac{\log\tau(x_n)}{\log n}=2r_n+O(1/\log n),\qquad
 \frac{\log\chi(n)}{\log n}=3-2r_n+O(1/\log n).
\]

For either \(F\) above we have \(F(M(n))\asymp\pi(n)\).
For large \(t\), take the first \(n\) with \(M(n)\ge t\).
Such an \(n\) exists by \eqref{eq:qm}. Although we do not assume
that \(M\) is increasing, monotonicity of \(\pi\) gives
\[
 1\le M(n)/t\le M(n)/M(n-1)\le (n/(n-1))^3.
\]
Thus \(F(t)\asymp\pi(n)\) by \eqref{eq:sharp-volume} with
\(u=1,1/2\). Since \(M(n)=n^{3-r_n}\),
\[
 -\frac{\log F(t)}{\log t}=\frac{r_n}{3-r_n}+O(1/\log n).
\]
The same estimate holds at \(t=M(n)\) for every large \(n\).
As \(s\mapsto s/(3-s)\) is increasing, we conclude that
\[
 \liminf_{t\to\infty}\frac{-\log F(t)}{\log t}
 =\frac{\rho_-}{3-\rho_-},\qquad
 \limsup_{t\to\infty}\frac{-\log F(t)}{\log t}
 =\frac{\rho_+}{3-\rho_+}.
\]

In particular, if any one of these exponents exists, they all
exist. In this case write \(\rho=\rho_-=\rho_+\) and define
\(\eta,\delta\) by
\[
 \tau(x)=|x|^{-1-\eta+o(1)}\quad(|x|\to\infty),\qquad
 \EE[1-e^{-h|\mathcal C_0|}]=h^{1/\delta+o(1)}\quad(h\downarrow0).
\]
Taking \(t=1/h\) gives
\[
 1+\eta=2\rho,\qquad \frac1\delta=\frac{\rho}{3-\rho},
 \qquad \delta=\frac{5-\eta}{1+\eta}.
\]
Thus \(\eta<1\), \(\delta>2\) and equality holds in Hutchcroft's
hyperscaling inequality~\cite[(2.4)]{hutch},
\[
 (2-\eta)(\delta+1)=3(\delta-1).
\]

\section{The incipient infinite cluster and capacity}\label{sec:iic}

As announced in Section \ref{sec:intro}, we discuss two consequences of our result and only sketch the arguments.

\begin{claim}[Incipient infinite cluster]\label{cl:iic}
There is a probability measure \(\PP_{\mathrm{IIC}}\) on bond configurations such
that for every cylinder event \(E\),
\begin{equation}\label{eq:iic}
 \PP_{\mathrm{IIC}}(E)=\lim_{R\to\infty}\PP(E\mid A_R)
       =\lim_{p\downarrow p_c}\PP_p(E\mid 0\conn\infty)
       =\lim_{|z|\to\infty}\PP(E\mid 0\conn z).
\end{equation}
In the last limit, we may replace \(z\) by any nonempty finite
set sequence \(\{T_n\}_{n\ge 1}\) with \(\min_{y\in T_n}|y|\to\infty,~ n\to\infty\).
\end{claim}

\noindent\emph{Sketch.}
To apply Basu and Sapozhnikov~\cite[Theorem~1.1 and Remark~2.1]{bs},
we need quasi-multiplicativity for arbitrary sets.
Write \(D(m)=\{x\in\ZZ^3:\|x\|_1\le m\}\) and let \(\partial D(m)\)
be its inner vertex boundary. Let \(\PP_{p,U}\)
denote percolation at \(p\) in a finite connected \(U\) containing
\(D(4m)\setminus D(m-1)\). For \(X\subseteq U\cap D(m)\)
and \(Y\subseteq U\setminus D(4m)\), it suffices to show
that, uniformly for \(p\in [p_c,p_c+\delta]\),
\begin{equation}\label{eq:bs}
 \PP_{p,U}(X\conn Y)\ge c\,\PP_{p,U}(X\conn \partial D(2m))
                            \PP_{p,U}(Y\conn \partial D(2m)).
\end{equation}

\nopagebreak[3]
Take two prescribed paths of diameter at least \(r\) in
\(B(4r)\). On each path mark one vertex at each of \(r+1\)
consecutive levels of a suitable coordinate. In a fixed enlargement
of \(B(4r)\) at \(p_c\), each mark on the first path reaches the
second with probability at least \(c\pi(r)\) by \eqref{hit} and
\eqref{eq:sharp-local}, since \(\pi(4r)\asymp\pi(r)\) and
\(S(r)\le Cr\pi(r)\).
For the number \(Z\) of successful marks, BK for distinct clusters
and \eqref{tree} for a common cluster give
\(\EE Z^2\le(\EE Z)^2+12S(r)\EE Z\). Since \(\EE Z\ge cr\pi(r)\),
the two paths connect with probability at least \(c\).
This last bound holds for \(p\ge p_c\) by monotonicity.

Now take any two paths from \(X\) and \(Y\) to \(\partial D(2m)\).
Starting at their endpoints on \(\partial D(2m)\), follow each path
back to distance \(r=\lfloor\lambda m\rfloor\) from its endpoint.
Call the two pieces \(T,T'\). Join the endpoints on \(\partial D(2m)\)
by a sequence of \(O_\lambda(1)\) points on this boundary at successive
distances at most \(r\). Center a box of radius \(r\) at each point,
including the endpoints. For small fixed \(\lambda>0\) and large
\(m\) the enlarged boxes lie in the annulus.

For successive boxes \(Q,Q'\) we have
\(
 \PP_{p,U}(T\conn Q')\ge c\,\PP_{p,U}(T\conn Q).
\)
Write \(jQ\) for the concentric box of radius \(jr\). If \(T\)
misses \(2Q\), any path from \(T\) to \(Q\) has a piece of diameter
at least \(r\) in \(2Q\). Wire \(T\) to a new source by sure bonds
and apply \eqref{uniform}, using the preceding bound for this piece
and a line segment of length \(r\) in \(Q'\). If \(T\) meets \(2Q\),
then \(T\subseteq4Q\) since its diameter is at most \(2r\), and
we use the bound directly. The same argument with \(T'\)
in place of the last box gives \(\PP_{p,U}(T\conn T')\ge c\).

Thus every path from \(X\) to \(\partial D(2m)\) is hit from
\(Y\) in fresh bonds with probability at least
\(c\,\PP_{p,U}(Y\conn\partial D(2m))\), by \eqref{uniform} with
\(Y\) wired. Applying \eqref{uniform} again, this time with \(X\)
wired, gives \eqref{eq:bs}. Bounded \(m\) can be handled
by opening the entire annulus. The remaining hypothesis of~\cite{bs}
holds since there is almost surely at most one infinite
cluster on \(\ZZ^3\) for each \(p\) \cite{grimmett}.

\begin{remark}[Volume growth of the IIC]
Both tail bounds in \eqref{eq:sharp-conditional} hold under
\(\PP_{\mathrm{IIC}}\), with the conditioning on \(A_n\) removed.

Indeed, for any event \(E\) determined by the bonds in \(B(2n)\)
and \(R>3n\), independence and \eqref{eq:qm} give
\[
 \PP(E\mid A_R)
 \le \frac{\PP(E\cap A_n)W(3n,R)}{\pi(R)}
 \le C\PP(E\mid A_n).
\]
This gives the lower tail immediately. For the upper tail,
the endpoint arms in \eqref{vol:arms} all lie in \(B(2n)\).
Thus, on intersecting the event on the left of
\eqref{vol:arms} with \(A_R\), we gain an additional factor
\(W(3n,R)\) on the right. Repeating the moment estimate gives
\[
 \EE[V_n^k\mid A_R]\le (Ck^{a/3}M(n))^k .
\]
The same bound holds under \(\PP_{\mathrm{IIC}}\) by first
restricting the connections defining \(V_n\) to a finite box
and then letting the box grow. The upper tail follows as before.

Consequently, by Borel--Cantelli along dyadic scales and
\eqref{eq:qm}, \(\PP_{\mathrm{IIC}}\)-almost surely, for all
sufficiently large \(n\),
\[
 \frac{cM(n)}{(\log\log n)^{2-\kappa}}
 \le U_n\le V_n
 \le CM(n)(\log\log n)^{a/3}.
\]
In particular, almost surely,
\[
 \liminf_{n\to\infty}\frac{\log V_n}{\log n}=3-\rho_+,
 \qquad
 \limsup_{n\to\infty}\frac{\log V_n}{\log n}=3-\rho_-,
\]
and likewise for \(U_n\).
\end{remark}

\begin{claim}[Percolation capacity]\label{cl:cap}
For every nonempty finite \(A\subset\ZZ^3\),
\begin{equation}\label{eq:pcap}
 \operatorname{pCap}(A)
 :=\lim_{|z|\to\infty}\frac{\PP(A\conn z)}{\tau(z)}
 =\lim_{R\to\infty}\frac{\PP(A\conn\partial B(R))}{\pi(R)} .
\end{equation}
For fixed nonempty finite \(A,B\subset\ZZ^3\),
\[
 \lim_{|z|\to\infty}\frac{\PP(A\conn z+B)}{\tau(z)}
       =\operatorname{pCap}(A)\operatorname{pCap}(B).
\]
Writing \(\mathcal P(A)\) for the probability measures on \(A\),
we have, uniformly in \(A\),
\begin{equation}\label{eq:energy}
 \operatorname{pCap}(A)\asymp
 \left(\min_{\mu\in\mathcal P(A)}
       \sum_{x,y\in A}\mu(x)\mu(y)\pi(|x-y|)\right)^{-1}.
\end{equation}
In particular \(\operatorname{pCap}(B(r))\asymp1/\pi(r)\).
\end{claim}

\noindent\emph{Sketch.}
Let \(T_n\) tend to infinity as in Claim~\ref{cl:iic} and put
\(q_{T_n}(x)=\PP(x\conn T_n)\). Fix \(x\) and let \(F\) be the event
that all bonds in a fixed rectangular box containing \(0,x\)
and invariant under \(y\mapsto x-y\) are open. On \(F\) the events
\(\{0\conn T_n\}\) and \(\{x\conn T_n\}\) coincide. Thus
\[
 \frac{q_{T_n}(x)}{q_{T_n}(0)}
 =\frac{\PP(F\mid 0\conn T_n)}{\PP(F\mid x\conn T_n)}
 \longrightarrow 1
\]
by Claim~\ref{cl:iic} and reflection. Both conditional probabilities
are at least \(\PP(F)>0\) by Harris-FKG inequality.

Taking \(T_n=\{z\}\) gives \(\tau(z-x)/\tau(z)\to1\). Together
with \(\pi(n)\to0\) and Claim~\ref{cl:iic}, this verifies the
hypotheses of \cite[Corollary~A.7]{cglz},
which gives the first limit in \eqref{eq:pcap}. For general \(T_n\),
\(q_{T_n}(0)\to0\), and by BK the probability that two distinct clusters
join \(A\) to \(T_n\) is \(O_A(q_{T_n}(0)^2)=o(q_{T_n}(0))\). The localization argument of \cite[(A.18)--(A.19)]{cglz}
applies with \(T_n\) in place of \(z\). Inclusion--exclusion then gives
\(\PP(A\conn T_n)/q_{T_n}(0)\to\operatorname{pCap}(A)\).
Take \(T_n=\partial B(R)\) for the second limit. For \(T_n=z+B\)
use \(q_{T_n}(0)=\PP(B\conn -z)\) to obtain the product formula.

For the lower bound in \eqref{eq:energy}, apply the second moment
method as in \cite[Section~6.1]{cglz}. Write \(I(\mu)\) for the
sum in \eqref{eq:energy} and put
\(Y=\sum_{x\in A}\mu(x)\ind_{\{x\conn z\}}\).
Then \(\EE Y\sim\tau(z)\) and
\(\limsup_{|z|\to\infty}\EE Y^2/\tau(z)\le C I(\mu)\).
Indeed, for \(x\ne y\) use \eqref{three} and \eqref{eq:sharp-pair},
and for \(x=y\) use \(\pi(0)=1\).

For the upper bound take a minimizing \(\mu\)
and explore from \(z\) to \(A\) in a large box.
Take \(z\) so far away that \(|z-x|>|x-y|\) for all \(x,y\in A\).
If the path ends at \(x\), follow it back to distance
\(|x-y|\) from \(x\) for each \(y\in A\setminus\{x\}\). In fresh
bonds \(y\) hits this piece with probability at least \(c\pi(|x-y|)\)
by \eqref{hit} and \eqref{eq:sharp-local}. For \(y=x\) the hitting
probability is one. By \eqref{uniform}, summing
with weights \(\mu(y)\) and letting the box grow gives
\[
 \EE[Y\mid z\conn A]\ge
 c\min_{x\in A}\sum_{y\in A}\mu(y)\pi(|x-y|)\ge c I(\mu).
\]
The last inequality follows by the minimization of \(\mu\). Now use \(\EE Y=\PP(z\conn A)\EE[Y\mid z\conn A]\).
For \(A=B(r)\), the uniform measure has energy at most \(C\pi(r)\)
by \eqref{eq:qm}, and every probability measure has energy at
least \(\pi(2r)\asymp\pi(r)\).

\begin{remark}[Tasaki's intersection condition]\label{rem:tasaki}
Take \(L=4n\) in~\cite[p.~54]{tasaki} and put
\[
 U=\big([-3n,3n]\times[-2n,2n]^2\big)\cap\ZZ^3,\qquad
 x_1=(-n,0,0),\quad x_2=(n,0,0).
\]
Let \(F_i\) be the section of \(U\) through \(x_i\) perpendicular
to the first coordinate axis. Uniformly in \(n\ge1\),
\[
 \PP_{p_c,U}(x_1\conn x_2\mid x_1\conn F_2,\,x_2\conn F_1)\ge c.
\]
Indeed, put \(r=\lfloor\lambda n\rfloor\) for a small fixed
\(\lambda>0\) and take \(n\) large. For \(i=1,2\) take any path \(T_i\)
from \(x_i\) to \(x_i+\partial B(r)\) in \(x_i+B(r)\).
The chain of boxes used in the proof of Claim~\ref{cl:iic}
gives \(\PP_{p_c,U}(T_1\conn T_2)\ge c\). Indeed, we may place
the centers at intervals of at most \(r\) along the segment
from \(x_1\) to \(x_2\), so that all the enlarged boxes lie in \(U\).
Apply \eqref{uniform} at \(x_1\) with target \(x_1+\partial B(r)\)
and test set \(T_2\). This gives \(\PP_{p_c,U}(x_1\conn T_2)\ge c\pi(r)\)
for every \(T_2\). A second application at \(x_2\), with target
\(x_2+\partial B(r)\) and test set \(\{x_1\}\), gives
\(\PP_{p_c,U}(x_1\conn x_2)\ge c\pi(r)^2\).
This connection implies the conditioning event, whose probability
is at most \(\pi(r)^2\) since the two radius-\(r\) boxes are disjoint.
For bounded \(n\) we may open the segment between the two points.
\end{remark}

\end{document}